\documentclass[reqno, 10pt]{amsart}
\usepackage{amssymb,mathrsfs}
\usepackage[usenames, dvipsnames]{color}
\usepackage{esint}
\usepackage[colorlinks=true,linkcolor=blue,citecolor=red,urlcolor=black]{hyperref}
\usepackage{todonotes}
\usepackage{verbatim}
\usepackage{enumerate}
\usepackage{bbm}
\usepackage{tikz}
\usetikzlibrary{patterns}

\usepackage{cite}
\usepackage[nobysame,non-sorted-cites,initials]{amsrefs}
\def\MR#1{}

\theoremstyle{plain}
\newtheorem{theorem}{Theorem}[section]
\newtheorem{lemma}[theorem]{Lemma}

\newtheorem{proposition}[theorem]{Proposition}

\theoremstyle{definition}

\theoremstyle{remark}
\newtheorem{remark}[theorem]{Remark}

\newcommand{\dv}{\operatorname{div}}

\newcommand{\dist}{\operatorname{dist}}

\numberwithin{equation}{section}

\newcommand{\bR}{\mathbb{R}}

\newcommand\cA{\mathcal{A}}

\newcommand\cD{\mathcal{D}}

\newcommand\cM{\mathcal{M}}

\makeatletter
\def\dashint{\operatorname%
	{\,\,\text{\bf--}\kern-.98em\DOTSI\intop\ilimits@\!\!}}
\makeatother

\newcommand\dashnorm[2]{\nparallel\kern-.2em #1 \Vert_{#2}}

\begin{document}
	\title[Optimal blow-up rate with imperfect bonding interfaces]{Optimal blow-up rate for the conductivity problem with imperfect bonding interfaces}

	\author[H. Dong]{Hongjie Dong}

	\author[Z. Yang]{Zhuolun Yang}

	\author[H. Zhu]{Hanye Zhu}

	\address[H. Dong]{Division of Applied Mathematics, Brown University, 182 George Street, Providence, RI 02912, USA}
	\email{Hongjie\_Dong@brown.edu}

	\address[Z. Yang]{Department of Mathematics, The Ohio State University, 231 West 18th Avenue, Columbus, OH 43210, USA}
	\email{yang.8242@osu.edu}

	\address[H. Zhu]{Department of Mathematics, Duke University, 120 Science Drive, Durham, NC 27708, USA}
	\email{hanye.zhu@duke.edu}

	\thanks{H. Dong was partially supported by the NSF under grant DMS-2350129}
	\thanks{Z. Yang was partially supported by the NSF under grant DMS-2550221}
	\thanks{H. Zhu was partially supported by the NSF under grants DMS-2006372 and DMS-2306726}

    \dedicatory{Dedicated to Professor YanYan Li on the occasion of his 65th birthday}



	\begin{abstract}
		We study the field concentration between two closely spaced inclusions with imperfect bonding interfaces of low-conductivity  type in dimensions $n\ge3$. For general boundary data, we showed in \cite{DongYangZhu-finite} that the gradient of the solution is bounded independently of the distance $\varepsilon$ between the inclusions when the bonding parameter $\gamma$ satisfies $\gamma\le 2/(n\mu)$, and grows at most like $\varepsilon^{(\alpha_0-1)/2}$ when $\gamma>2/(n\mu)$, where $\mu$ is the relative curvature of the inclusions and $\alpha_0\in(0,1)$ is an explicit exponent. In this paper, we prove that the latter estimate is optimal: for two balls of equal radii with equal conductivities in a larger ball, we find smooth boundary data for which the gradient blows up at the rate $\varepsilon^{(\alpha_0-1)/2}$. The blow-up comes from the zeroth spherical harmonic mode of the solution in the narrow region. The key ingredient is a functional setup for touching inclusions which allows us to approximately extend a solution defined near the point of contact to a global solution with boundary data. Hence, to prove the lower bound, it suffices to construct a suitable local solution. Our argument also applies when $n=2$, where it shows that the optimal blow-up rate obtained in \cite{DongYangZhu-finite} is also attained by boundary data which is even in $x_1$.
	\end{abstract}

	\maketitle

	\section{Introduction}\label{sec_intro}

	\subsection{Background}

	Our study is motivated by the field concentration phenomenon in composite materials. When two inclusions with extreme conductivities are closely located, the electric field in the narrow region between them may become very large, which can lead to material failure (see, for example, \cites{BASL,Kel}). The quantitative analysis of this phenomenon goes back to the work of Keller \cite{Keller}. For perfectly bonded inclusions, that is, when both the potential and the flux are continuous across the interfaces, it was proved in \cites{BV,LN,LV} that the gradient of the solution is bounded independently of the distance $\varepsilon$ between the inclusions, as long as their conductivities are bounded away from $0$ and $\infty$. When the conductivities degenerate to $\infty$ (perfect conductors) or $0$ (insulators), the gradient may blow up as $\varepsilon\to0$, and the optimal blow-up rates were obtained in \cites{AKLLL,AKL,BLY1,BLY2,Y1,Y2} and \cites{DLY2,DLY,li2024optimalgradientestimatesinsulated,LiYang23,Weinkove23}, respectively. We refer the reader to the surveys \cites{DY26,Kang} and the references therein.

	The situation changes when the bonding between the inclusions and the matrix is imperfect. A widely used model is the imperfect interface of low-conductivity type (LC-type), across which the normal flux is continuous while the potential has a jump proportional to the flux. See \cites{BenMil,fukushima2024finiteness}. For perfectly conducting inclusions with LC-type interfaces, Fukushima, Ji, Kang, and Li \cite{fukushima2024finiteness} showed that the gradient is bounded for two disks of equal radius in $\bR^2$ with the far-field potential $x_2$. In \cite{DongYangZhu26}, we showed that the gradient is bounded independently of $\varepsilon$ when the bonding parameter $\gamma$ is small, while it may blow up when $\gamma$ is large. See also \cite{DongLiZhao25}. Inclusions with finite conductivities and LC-type interfaces were studied in \cite{DongYangZhu-finite}, and the present paper is a continuation of that work.

	\subsection{Main result}

	Let $n\ge 2$. For a domain $\Omega\subset\bR^n$ containing two inclusions $\cD_1$ and $\cD_2$, we set $\widetilde\Omega:=\Omega\setminus\overline{(\cD_1\cup\cD_2)}$ and consider, as in \cite{DongYangZhu-finite}, the conductivity problem with imperfect bonding interfaces of LC-type
	\begin{equation}\label{robin}
		\begin{cases}
			\Delta u_+ =0&\mbox{in}~\widetilde\Omega,\\
			\Delta u_- =0&\mbox{in}~\cD_1\cup\cD_2,\\
			\partial_\nu u_+=k \partial_\nu u_-= -\gamma^{-1}(u_+-u_-)&\mbox{on}~\partial \cD_1\cup\partial\cD_2,\\
			u_+= \varphi&\mbox{on}~\partial\Omega,
		\end{cases}
	\end{equation}
	where $\nu$ is the unit normal vector pointing into $\cD_1\cup\cD_2$, $k\in(0,\infty)$ is the conductivity of both inclusions, and $\gamma>0$ is the bonding parameter. We write $x=(x',x_n)$ with $x'\in\bR^{n-1}$. Let $\varepsilon$ be the distance between the inclusions, and let $\mu$ be the relative curvature at the closest points, so that near the origin $\partial\cD_1$ and $\partial\cD_2$ are the graphs 
$$x_n=\varepsilon/2+h_1(x') \quad \mbox{and} \quad x_n=-\varepsilon/2+h_2(x')$$ 
with 
$$h_1(x')-h_2(x')=\mu|x'|^2+O(|x'|^{2+\sigma}) \quad \mbox{for}~|x'|<R_0,$$
where $\sigma\in(0,1)$ and $R_0>0$. We denote
	$$
	\Omega_r:=\big\{(x',x_n):~|x'|<r,~-\varepsilon/2+h_2(x')<x_n<\varepsilon/2+h_1(x')\big\}
	$$
	and
	\begin{equation}\label{alpha_zero}
		\alpha_0:=\frac{-(n-1)+\sqrt{(n-1)^2+8/(\mu\gamma)}}{2}.
	\end{equation}
	Then $\alpha_0(\alpha_0+n-1)=2/(\mu\gamma)$, and $0<\alpha_0<1$ if and only if $\gamma>2/(n\mu)$. When $n\ge3$, it was proved in \cite{DongYangZhu-finite}*{Theorem 1.5} that, for general domains and boundary data, the solution of \eqref{robin} satisfies $|\nabla u|\le C\|\varphi\|_{L^\infty(\partial\Omega)}$ in $\Omega_{R_0/2}$ when $\gamma\le 2/(n\mu)$, and
	\begin{equation}\label{upper_zero}
		|\nabla u(x)|\le C\|\varphi\|_{L^\infty(\partial\Omega)}(\varepsilon+|x'|^2)^{\frac{\alpha_0-1}{2}}\quad\mbox{in}~\Omega_{R_0/2}
	\end{equation}
	when $\gamma>2/(n\mu)$, where $C$ is independent of $\varepsilon$. For solutions which are odd in one of the variables $x_1,\ldots,x_{n-1}$, a better estimate holds, and it is optimal, as shown by the example $\varphi=x_1$. See \cite{DongYangZhu-finite}*{Theorems 1.1 and 1.2}. For general data, \cite{DongYangZhu-finite} did not address whether the threshold $2/(n\mu)$ is sharp and whether \eqref{upper_zero} is optimal.
    When $n=2$, the estimate \eqref{upper_zero} for $\gamma>1/\mu$ was proved in \cite{DongYangZhu-finite}*{Theorem 1.4} for general domains and boundary data. In this case, $\alpha_0$ coincides with the exponent for odd solutions, so that \eqref{upper_zero} is optimal by the same example $\varphi=x_1$. Moreover, the gradient is bounded independently of $\varepsilon$ when $\gamma<1/\mu$, and it may blow up when $\gamma\ge1/\mu$. In this paper, we answer both questions for two balls with equal conductivities.  We also show that when $n=2$, the blow-up rate in \eqref{upper_zero} is attained by boundary data which is even in $x_1$. Our main result is the following, where for simplicity we only consider balls of the same radii with the same conductivity constant. See Remark \ref{rem6.2} for more general case.

	\begin{theorem}\label{thm_main}
		Let $n\ge 2$, $\mu>0$, $k>0$, and $\gamma>2/(n\mu)$. For $\varepsilon\in(0,1/(4\mu))$, let $\Omega=B_{5/\mu}$, and let $\cD_1$ and $\cD_2$ be the balls of radius $1/\mu$ centered at $(0',1/\mu+\varepsilon/2)$ and $(0',-1/\mu-\varepsilon/2)$, respectively. Then there exist a function $\varphi\in C^\infty(\partial\Omega)$, which is independent of $\varepsilon$, radially symmetric in $x'$, and even in $x_n$, and positive constants $c$, $C$, and $\varepsilon_0$, such that for any $\varepsilon\in(0,\varepsilon_0)$, the solution $u$ of \eqref{robin} satisfies
		\begin{equation}\label{main_lower}
			\|\nabla u\|_{L^\infty(\Omega_{c\sqrt\varepsilon})}\ge\frac{1}{C}\varepsilon^{\frac{\alpha_0-1}{2}},
		\end{equation}
		where $\alpha_0$ is defined as in \eqref{alpha_zero}. Here $\varphi$, $c$, $C$, and $\varepsilon_0$ depend only on $n$, $k$, $\gamma$, and $\mu$.
	\end{theorem}

	\begin{remark}\label{rem_k_infty_intro}
		Theorem~\ref{thm_main} also holds for perfectly conducting inclusions, that is, when \eqref{robin} is replaced by
		\begin{equation*}
			\begin{cases}
				\Delta u=0 & \mbox{in}~\widetilde{\Omega},\\
				u+\gamma\partial_\nu u=U_j & \mbox{on}~\partial \cD_j,\quad j=1,2,\\
				\displaystyle\int_{\partial \cD_j}\partial_\nu u\,d\sigma=0 & j=1,2,\\
				u=\varphi & \mbox{on}~\partial\Omega,
			\end{cases}
		\end{equation*}
		where the constants $U_j$ are determined by the zero-flux conditions. See \cites{fukushima2024finiteness,DongYangZhu26}. The changes in the proof are listed in Remark~\ref{rem_k_infty}. Since \eqref{upper_zero} also holds in this (see \cite{DongYangZhu-finite}*{Remark 1.6}), the blow-up rate $\varepsilon^{(\alpha_0-1)/2}$ is optimal for perfectly conducting inclusions as well.
	\end{remark}

	In view of \eqref{upper_zero}, the lower bound \eqref{main_lower} is optimal. Together with \cite{DongYangZhu-finite}*{Theorems 1.4 and  1.5}, Theorem~\ref{thm_main} also shows that $2/(n\mu)$ is the threshold of $\gamma$ for the boundedness of the gradient with general boundary data when $n\ge2$.

	\subsection{Main ideas and organization}

	In the narrow region, the exponent $\alpha_0$ is associated with the zeroth spherical harmonic mode of the solution in $x'$. Therefore, we consider boundary data which is radially symmetric in $x'$ and even in $x_n$, so that the solution has the same symmetry. 

	Following the idea of \cite{DLY}, where the insulated conductivity problem was studied, we reduce the problem in the narrow region to an ordinary differential equation for the vertical average $\bar u$ of the solution. Using this equation, we show that $\bar u(r)-g(0')$, where $g$ is the trace of the interior potential, is a multiple $\kappa_\varepsilon$ of a homogeneous solution $\psi_\varepsilon$ comparable to $(\varepsilon+r^2)^{\alpha_0/2}$, plus a remainder of lower order, with bounds independent of $\varepsilon$. To obtain the blow-up rate $\varepsilon^{(\alpha_0-1)/2}$, we only need to show that $\kappa_\varepsilon$ stays away from zero as $\varepsilon\to0$. By a compactness argument, this is the case if the corresponding coefficient $\kappa(u^0)$ of the solution $u^0$ for touching inclusions is positive. Thus we look for symmetric boundary data with $\kappa(u^0)>0$.

	However, $\kappa(u^0)$ depends on $\varphi$ only implicitly. The key ingredient of the proof is a functional setup for touching inclusions. In this setup, we show that $|\kappa(u)|$ is controlled by the $L^2$ norm of $u$ on an annulus around the origin (Lemma~\ref{lemma_kappa}), and then use a duality argument to prove that a symmetric solution defined near the origin can be approximated on such an annulus by global solutions in $\Omega$ with smooth symmetric boundary data (Lemma~\ref{lemma_approximation}). With these two lemmas, the problem is reduced to constructing a local solution $w$ in a small ball with $\kappa(w)>0$. We prescribe the value $1$ on the part of the boundary of the ball in the matrix and the value $0$ on the part of the boundary in the inclusions. Then the interior potential of $w$ is small, and a barrier gives a positive lower bound for the vertical average of $w$. The boundary data in Theorem \ref{thm_main} is then obtained by approximation.

	More generally, the argument links local solutions near the point of contact to global boundary data: the leading-order behavior of a local solution near the point of contact, described here by the coefficient $\kappa$, is attained up to a small error by the solution with suitable smooth boundary data. We expect this link to be helpful in deriving asymptotic expansions of the gradient of solutions. For instance, the asymptotic expansion of the gradient for the insulated conductivity problem in dimensions $n\ge3$ remains an interesting open problem. See \cite{DY26}.

	The rest of the paper is organized as follows. In the next section, we set up the problem for touching inclusions, study the limit of solutions as $\varepsilon\to0$, and recall a local gradient estimate from \cite{DongYangZhu-finite}. In Section~\ref{sec_zero_mode}, we derive an ordinary differential equation for the vertical average of a symmetric solution, decompose it into a leading part plus a remainder, and define the leading coefficient $\kappa$. Section~\ref{sec_local} is devoted to the construction of the local solution $w$, and in Section~\ref{sec_datum}, we approximate $w$ by solutions with smooth boundary data. Finally, Theorem~\ref{thm_main} is proved in Section~\ref{sec_proof}, where we also explain the changes for perfectly conducting inclusions.

    \subsection{Use of AI tools}
Under the authors' suggestions and guidance, GPT-6 Astra provided a construction of the boundary data with no explicit connection to the local solution. We modified this construction and instead chose boundary data whose solution approximates the local solution (Section 5), which we find more natural. We also used Claude Opus 5.5 to help edit the text, check the mathematical arguments, and create the two figures. We reviewed all statements and proofs in the final manuscript. 

	\section{Preliminaries}\label{sec_prelim}

	In this section, we fix the notation, set up the problem for touching inclusions (Lemma~\ref{lemma_touching}), and show that the solutions of \eqref{robin} converge to the solution for touching inclusions as $\varepsilon\to0$ (Lemma~\ref{lemma_convergence}). We also recall a local gradient estimate from \cite{DongYangZhu-finite} (Theorem~\ref{thm_local_gradient}).

	\subsection{Setup and notation}

	Without loss of generality, we may assume $\mu=1$ throughout the rest of the paper. Indeed, the change of variables $x\mapsto\mu x$ reduces the general case to this one, with $\varepsilon$ and $\gamma$ replaced by $\mu\varepsilon$ and $\mu\gamma$, respectively. Note that $\alpha_0$ depends only on $n$ and $\mu\gamma$, so it is unchanged. We fix $n\ge 2$, $k>0$, and $\gamma>0$. The condition $\gamma>2/n$ is imposed from Section~\ref{sec_zero_mode} on. Thus
	$$
	\Omega=B_5,\quad \cD_1=B_1\big((1+\varepsilon/2)e_n\big),\quad\cD_2=B_1\big(-(1+\varepsilon/2)e_n\big),\quad\varepsilon\in[0,1/4),
	$$
	where $e_n=(0',1)$. When $\varepsilon=0$, the two inclusions touch at the origin. Near the origin, the lower part of $\partial\cD_1$ and the upper part of $\partial\cD_2$ are
	$$
	\Gamma_\pm=\big\{\big(x',\pm(\varepsilon/2+h_1(x'))\big):~|x'|<1/2\big\},
	$$
	where $h_1(x')=-h_2(x')=1-\sqrt{1-|x'|^2}$. Then $h_1$ and $h_2$ are smooth in $\overline{B'_{1/2}}$, $h_1(0')=|\nabla h_1(0')|=0$, and $h_1-h_2=|x'|^2+O(|x'|^4)$, so that the assumptions on the inclusions in \cite{DongYangZhu-finite} hold with $\mu=1$ and $R_0=1/2$. Moreover,
	\begin{equation}\label{h_bounds}
		\frac{|x'|^2}{2}\le h_1(x')\le|x'|^2\quad\mbox{and}\quad|\nabla h_1(x')|\le 2|x'|\quad\mbox{for}~|x'|<1/2.
	\end{equation}
	As in \cite{DongYangZhu-finite}, for $|x_0'|+r\le 1/2$, we denote
	$$
	\Omega_{x_0,r}:=\big\{(x',x_n):~|x'-x_0'|<r,~-\varepsilon/2+h_2(x')<x_n<\varepsilon/2+h_1(x')\big\},\quad\Omega_r:=\Omega_{0,r},
	$$
	and $B'_r(x_0')$ denotes the ball in $\bR^{n-1}$ of radius $r$ centered at $x_0'$. When the dependence on $\varepsilon$ needs to be indicated, we write $\cD_i^\varepsilon$, $\widetilde\Omega^\varepsilon$, $\Omega^\varepsilon_r$, and $u^\varepsilon$, and set $\cD^\varepsilon:=\cD_1^\varepsilon\cup\cD_2^\varepsilon$.

	For $\varepsilon>0$, the problem \eqref{robin} has a unique piecewise $H^1$ solution, which minimizes
	\begin{equation}\label{functional}
		I[v]=\int_{\widetilde\Omega}|\nabla v_+|^2+k\int_{\cD_1\cup\cD_2}|\nabla v_-|^2+\gamma^{-1}\int_{\partial\cD_1\cup\partial\cD_2}|v_+-v_-|^2
	\end{equation}
	among piecewise $H^1$ functions with $v_+=\varphi$ on $\partial\Omega$. See \cite{DongYangZhu-finite}*{Lemma 2.2}. Moreover, by the maximum principle in \cite{DongYangZhu-finite}*{Lemma 2.1},
	\begin{equation}\label{max_principle}
		\inf_{\partial\Omega}\varphi\le u\le\sup_{\partial\Omega}\varphi\quad\mbox{in}~\Omega.
	\end{equation} We call a function $f$ \emph{symmetric} if $f(Ox',x_n)=f(x',x_n)=f(x',-x_n)$ for every orthogonal $(n-1)\times(n-1)$ matrix $O$. When $n=2$, this means that $f$ is even both in $x_1$ and $x_2$. By uniqueness, $u$ is symmetric when $\varphi$ is (for $\varepsilon=0$, see Lemma~\ref{lemma_touching}), and then the interior traces $g_1=u_-|_{\Gamma_+}$ and $g_2=u_-|_{\Gamma_-}$ coincide as functions of $x'$. We write
	\begin{equation}\label{def_g}
		g(x'):=u_-\big(x',\varepsilon/2+h_1(x')\big)=u_-\big(x',-\varepsilon/2+h_2(x')\big),\quad |x'|<1/2,
	\end{equation}
	which is radial, and we also write $g(r)$ for its value at $|x'|=r$.

	\subsection{Touching inclusions}

	When $\varepsilon=0$, the domain $\widetilde\Omega^0$ has a cusp at the origin. Since the trace of $v_+\in H^1(\widetilde\Omega^0)$ on $\partial\cD^0\setminus\{0\}$ is locally square integrable, we may define
	$$
	\mathcal V:=\big\{v=(v_+,v_-):~v_+\in H^1(\widetilde\Omega^0),~v_-\in H^1(\cD^0),~v_+-v_-\in L^2(\partial\cD^0)\big\},
	$$
	its subspace $\mathcal V_0$ of functions with $v_+=0$ on $\partial\Omega$, and
	$$
	\mathcal E(v,w):=\int_{\widetilde\Omega^0}\nabla v_+\cdot\nabla w_++k\int_{\cD^0}\nabla v_-\cdot\nabla w_-+\gamma^{-1}\int_{\partial\cD^0}(v_+-v_-)(w_+-w_-),
	$$
	so that $\mathcal E(v,v)=I[v]$ when $\varepsilon=0$. For $\varphi\in C^\infty(\partial\Omega)$, we say that $u\in\mathcal V$ is a \emph{global solution} with boundary data $\varphi$ if $u_+=\varphi$ on $\partial\Omega$ and
	\begin{equation}\label{weak_touching}
		\mathcal E(u,\eta)=0\quad\mbox{for any}~\eta\in\mathcal V_0.
	\end{equation}
	Similarly, for $R\in(0,1/2]$, we define $\mathcal V(B_R)$ and $\mathcal E_R$ with $\widetilde\Omega^0$, $\cD^0$, and $\partial\cD^0$ replaced by their intersections with $B_R$, and let $\mathcal V_0(B_R)$ consist of the functions in $\mathcal V(B_R)$ with zero traces on $\partial B_R$. We say that $u\in\mathcal V(B_R)$ is a \emph{local solution in $B_R$} if
	\begin{equation}\label{weak_local}
		\mathcal E_R(u,\eta)=0\quad\mbox{for any}~\eta\in\mathcal V_0(B_R).
	\end{equation}
	The restriction to $B_R$ of a global solution is a local solution in $B_R$.

	\begin{lemma}\label{lemma_touching}
		Let $\varepsilon=0$.
		\begin{enumerate}
			\item There exists a constant $C$, depending only on $n$, $k$, and $\gamma$, such that
			\begin{equation}\label{coercive}
				\|v_+\|^2_{L^2(\widetilde\Omega^0)}+\|v_-\|^2_{L^2(\cD^0)}\le C I[v]\quad\mbox{for any}~v\in\mathcal V_0.
			\end{equation}
			\item For any $\varphi\in C^\infty(\partial\Omega)$, there exists a unique global solution $u$ with boundary data $\varphi$. Moreover, the maximum principle holds, and $u$ is symmetric if $\varphi$ is.
			\item Let $R\in(0,1/2]$. Then (a) holds in $B_R$, with a constant depending also on $R$. For any bounded $\zeta\in\mathcal V(B_R)$, there exists a unique local solution $u$ in $B_R$ with $u-\zeta\in\mathcal V_0(B_R)$, and $u$ is symmetric if $\zeta$ is. Moreover, the maximum principle holds in $B_R$.
		\end{enumerate}
	\end{lemma}

	\begin{proof}
		Given the coercivity estimate in (a), assertions (b) and (c) follow from standard arguments. See the proofs of \cite{DongYangZhu-finite}*{Lemmas 2.1 and 2.2}. As in the proof of \cite{DongYangZhu-finite}*{Lemma 2.2}, (a) follows from the Poincar\'e inequality for $v_+$, which vanishes on $\partial\Omega$, the Poincar\'e inequality with a boundary term in $\cD^0_i$, and the trace inequality for $v_+$ on $\partial\cD^0_i\cap\{|x'|>1/4\}$, together with the jump term in $I[v]$. The same argument gives (a) in $B_R$.
	\end{proof}

	\subsection{Convergence as \texorpdfstring{$\varepsilon\to0$}{epsilon tends to zero}}

	\begin{figure}[tb]
		\centering
		\begin{tikzpicture}[x=5cm,y=5cm,>=latex,font=\small]
			\def\e{0.16}
			\def\d{0.4}
			\def\w{0.05}
			\def\X{0.75}
			\def\Y{0.5}
			\begin{scope}
				\clip (-\X,-\Y) rectangle (\X,\Y);
				\begin{scope}
					\clip (-\X,-1) rectangle (-\d,1) (\d,-1) rectangle (\X,1);
					\fill[black!12,even odd rule] (0,1) circle (1+\w) (0,1) circle (1);
					\fill[black!12,even odd rule] (0,-1) circle (1+\w) (0,-1) circle (1);
				\end{scope}
				\fill[black!35] plot[domain=-\d:\d,samples=50] (\x,{\e/2+1-sqrt(1-\x*\x)})
				-- plot[domain=\d:-\d,samples=50] (\x,{-\e/2-1+sqrt(1-\x*\x)}) -- cycle;
				\draw[dashed] (0,1) circle (1);
				\draw[dashed] (0,-1) circle (1);
				\draw[thick] (0,1+\e/2) circle (1);
				\draw[thick] (0,-1-\e/2) circle (1);
				\draw[densely dotted] (-\d,-\Y) -- (-\d,\Y);
				\draw[densely dotted] (\d,-\Y) -- (\d,\Y);
				\draw[dotted,thick] (0.68,0) ellipse (0.04 and 0.1);
				\draw[->] (-0.6,0.2) -- (-0.6,0.2+\e/2);
				\draw[->] (-0.6,-0.2) -- (-0.6,-0.2-\e/2);
			\end{scope}
			\node at (0,0.36) {$\cD^\varepsilon_1$};
			\node at (0,-0.36) {$\cD^\varepsilon_2$};
			\draw (-0.6,0.25) -- (-0.82,0.36) node[left] {$x\mapsto x+\varepsilon e_n/2$};
			\draw (-0.6,-0.25) -- (-0.82,-0.36) node[left] {$x\mapsto x-\varepsilon e_n/2$};
			\draw (0.72,0) -- (0.82,0) node[right] {$K$};
			\draw (0.6,0.172) -- (0.82,0.30) node[right] {$U^\delta_1$};
			\draw (0.6,-0.172) -- (0.82,-0.30) node[right] {$U^\delta_2$};
			\draw (-0.2,0) -- (-0.82,0) node[left] {$\Omega^\varepsilon_\delta$};
			\node[above] at (\d,\Y) {$|x'|=\delta$};
			\draw[->] (-0.95,-0.58) -- (-0.85,-0.58) node[right] {$x'$};
			\draw[->] (-0.95,-0.58) -- (-0.95,-0.48) node[above] {$x_n$};
		\end{tikzpicture}
		\caption{An illustration of the local domain. The dashed circles are $\partial\cD^0_1$ and $\partial\cD^0_2$, and the solid circles are $\partial\cD^\varepsilon_1$ and $\partial\cD^\varepsilon_2$. The shaded curved strips are $U^\delta_i$.}
		\label{fig_convergence}
	\end{figure}
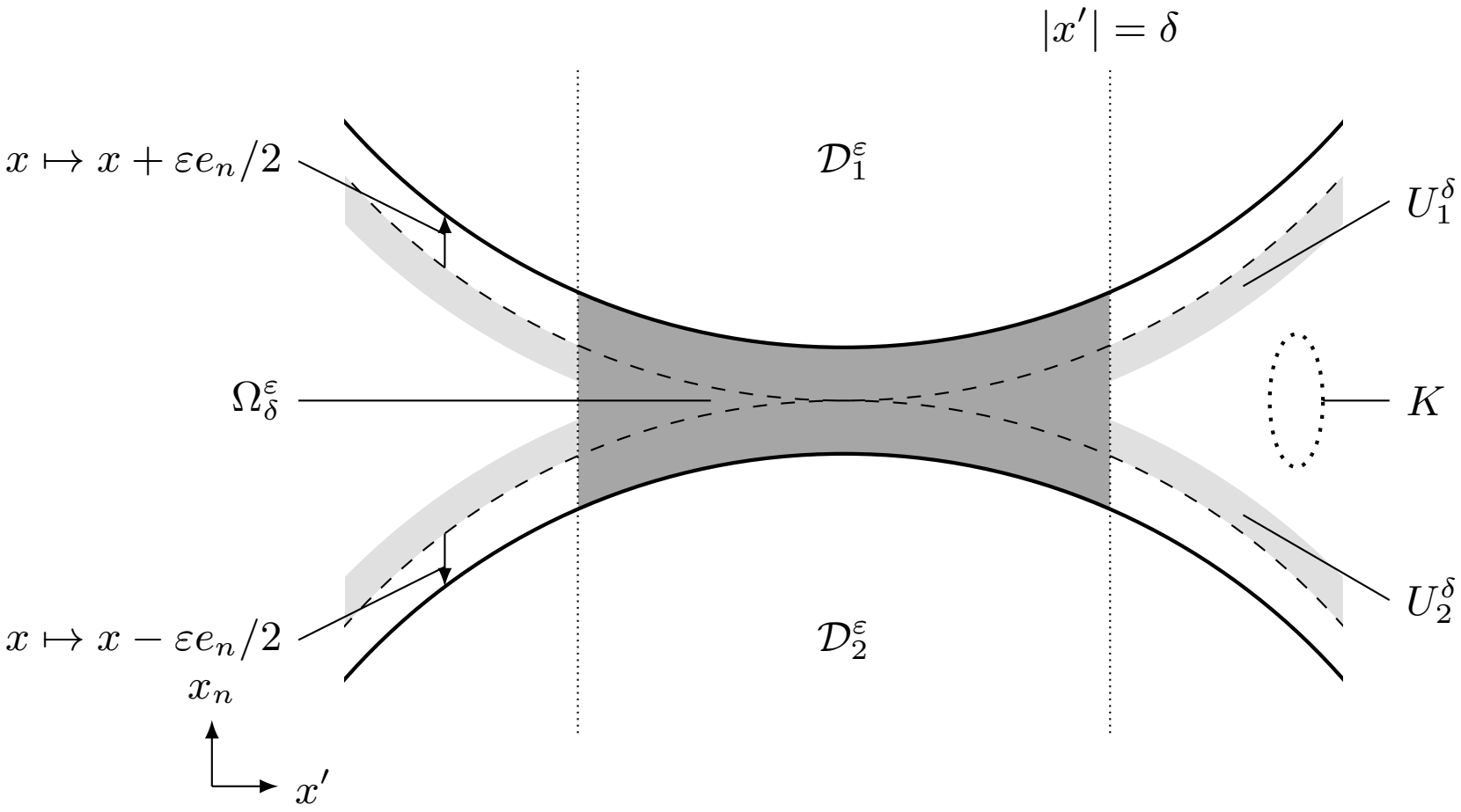

	\begin{lemma}\label{lemma_convergence}
		Let $\varphi\in C^\infty(\partial\Omega)$, let $u^\varepsilon$ be the solution of \eqref{robin} for $\varepsilon\in(0,1/4)$, and let $u^0$ be the global solution with boundary data $\varphi$ from Lemma \ref{lemma_touching} (b). Let $\beta\in(0,1)$. Then as $\varepsilon\to0$, $u^\varepsilon_+\to u^0_+$ in $C^{1,\beta}(K)$ for any compact set $K\subset\overline\Omega\setminus\overline{\cD^0}$, and
		\begin{align*}
			u^\varepsilon_-(x+\varepsilon e_n/2)&\to u^0_-(x)\quad\mbox{uniformly in}~\overline{\cD^0_1},\\
			u^\varepsilon_-(x-\varepsilon e_n/2)&\to u^0_-(x)\quad\mbox{uniformly in}~\overline{\cD^0_2}.
		\end{align*}
		Moreover, there exists a constant $C$, depending only on $n$, $k$, $\gamma$, $\beta$, and $\|\varphi\|_{L^\infty(\partial\Omega)}$, such that
		\begin{equation}\label{uniform_holder_inside}
			[u^\varepsilon_-]_{C^\beta(\cD^\varepsilon_i)}\le C\quad\mbox{for}~\varepsilon\in[0,1/4)~\mbox{and}~i=1,2.
		\end{equation}
	\end{lemma}

	\begin{proof}
		A similar result was proved in \cite{DYZ24}*{Theorem 2.5} for the perfect conductivity problem with $p$-Laplacian, and we follow the framework of its proof. Compared with \cite{DYZ24}, the main difference is that the transmission conditions involve the traces of $u^\varepsilon_\pm$ on the interfaces $\partial\cD^\varepsilon_i$, which move with $\varepsilon$, so that we need the convergence of $u^\varepsilon$ up to the interfaces. See Figure~\ref{fig_convergence} for an illustration of the local domain. First, we take $\tilde\varphi\in C^\infty(\overline\Omega)$ such that $\tilde\varphi=\varphi$ on $\partial\Omega$ and $\tilde\varphi=0$ in $B_4$. Since $\tilde\varphi$ is admissible in \eqref{functional} for all $\varepsilon$, we have $I[u^\varepsilon]\le\|\nabla\tilde\varphi\|^2_{L^2(\Omega)}$. By \eqref{max_principle}, $|u^\varepsilon|\le\|\varphi\|_{L^\infty(\partial\Omega)}$. Next, for $\delta\in(0,1/4)$ and $\beta'\in(0,1)$, \cite{DongYangZhu-finite}*{Lemma 2.3}, with $R_0$ replaced by $2\delta$, gives
		\begin{equation}\label{uniform_holder}
			[u^\varepsilon_-]_{C^{\beta'}(\cD^\varepsilon_i)}\le C\quad\mbox{and}\quad\|u^\varepsilon_+\|_{C^{1,\beta'}(\widetilde\Omega^\varepsilon\setminus\Omega^\varepsilon_\delta)}\le C_\delta,
		\end{equation}
		where $C$ and $C_\delta$ are independent of $\varepsilon$, since each $\cD^\varepsilon_i$ is a translate of the unit ball and the inclusions are at distance at least $\delta^2/4$ from each other outside $\Omega^\varepsilon_{\delta/2}$. In particular, \eqref{uniform_holder_inside} holds for $\varepsilon\in(0,1/4)$.

		Let $U^\delta_i:=\{x\in\widetilde\Omega^0\setminus\overline{\Omega^0_\delta}:~\dist(x,\cD^0_i)<\delta^2/8\}$. Since compact subsets of $\overline\Omega\setminus\overline{\cD^0}$ stay away from the interfaces, we use the strips $U^\delta_i$ to obtain the convergence of $u^\varepsilon_+$ up to $\partial\cD^\varepsilon_i$. For small $\varepsilon$, the translation $x\mapsto x\pm\varepsilon e_n/2$ maps $\overline{U^\delta_i}$ into $\overline{\widetilde\Omega^\varepsilon}\setminus\Omega^\varepsilon_\delta$ and $\overline{\cD^0_i}$ onto $\overline{\cD^\varepsilon_i}$, so that the translated functions $u^\varepsilon_+(\cdot\pm\varepsilon e_n/2)$ and $u^\varepsilon_-(\cdot\pm\varepsilon e_n/2)$ are defined on the fixed sets $\overline{U^\delta_i}$ and $\overline{\cD^0_i}$, respectively. By \eqref{uniform_holder} with $\beta'=(1+\beta)/2$, the Arzel\`a--Ascoli theorem, and a diagonal argument, any sequence $\varepsilon_j\to0$ has a subsequence, still denoted by $\{\varepsilon_j\}$, along which
		$$
		u^{\varepsilon_j}_+\to u^*_+~\mbox{in}~C^{1,\beta}(K)\quad\mbox{and}\quad u^{\varepsilon_j}_+(\cdot\pm\varepsilon_je_n/2)\to u^*_+~\mbox{in}~C^{1,\beta}(\overline{U^\delta_i})
		$$
		for any compact set $K\subset\overline\Omega\setminus\overline{\cD^0}$ and any $\delta\in(0,1/4)$, and 
		$$u^{\varepsilon_j}_-(\cdot\pm\varepsilon_je_n/2)\to u^*_- \mbox{ uniformly in}~ \overline{\cD^0_i} \mbox{ and weakly in}~ H^1(\cD^0_i).$$ 
		Taking $K=\overline\Omega\setminus B_3$, we have $u^*_+=\varphi$ on $\partial\Omega$. Let $K\subset\overline\Omega\setminus\overline{\cD^0}$ be compact and $\delta\in(0,1/4)$. Then $K\cap\overline{\cD^{\varepsilon_j}}=\emptyset$ for large $j$. By the convergences above, after the translations $x\mapsto x\pm\varepsilon_je_n/2$ in $\cD^{\varepsilon_j}_i$ and on $\partial\cD^{\varepsilon_j}_i$, and by the weak lower semicontinuity of the Dirichlet integral, we have
		$$
		\int_K|\nabla u^*_+|^2+k\int_{\cD^0}|\nabla u^*_-|^2+\gamma^{-1}\int_{\partial\cD^0\setminus B_{2\delta}}|u^*_+-u^*_-|^2\le\liminf_{j\to\infty}I[u^{\varepsilon_j}].
		$$
		Letting $K\nearrow\overline\Omega\setminus\overline{\cD^0}$ and $\delta\to0$, we obtain $I[u^*]\le\liminf_{j\to\infty}I[u^{\varepsilon_j}]\le\|\nabla\tilde\varphi\|^2_{L^2(\Omega)}$, so that $u^*\in\mathcal V$. Moreover, we have $|u^*|\le\|\varphi\|_{L^\infty(\partial\Omega)}$.

		It remains to show that $u^* = u^0$. Since $u^\varepsilon$ is the minimizer of \eqref{functional}, we have
		\begin{equation}\label{EL_eps}
			\int_{\widetilde\Omega^\varepsilon}\nabla u^\varepsilon_+\cdot\nabla\zeta_++k\int_{\cD^\varepsilon}\nabla u^\varepsilon_-\cdot\nabla\zeta_-+\gamma^{-1}\int_{\partial\cD^\varepsilon}(u^\varepsilon_+-u^\varepsilon_-)(\zeta_+-\zeta_-)=0
		\end{equation}
		for any piecewise $H^1$ function $\zeta$ with $\zeta_+=0$ on $\partial\Omega$. We fix $\delta\in(0,1/4)$ and take an arbitrary $\xi\in\mathcal V_0$ such that $\xi=0$ in $B_{2\delta}$. We decompose $\xi_+=\xi_0+\xi_1+\xi_2$, where $\xi_0$ is supported in a compact subset $K$ of $\overline\Omega\setminus\overline{\cD^0}$, and $\xi_i$ is supported in a compact subset of $U^\delta_i\cup\partial\cD^0_i$ for $i=1,2$. In particular, $\xi_+=\xi_i$ on $\partial\cD^0_i$. When $j$ is sufficiently large, we can take $\varepsilon=\varepsilon_j$ and
		$$
		\zeta_+=\xi_0+\xi_1(\cdot-\varepsilon_je_n/2)+\xi_2(\cdot+\varepsilon_je_n/2),\qquad\zeta_-=\xi_-(\cdot\mp\varepsilon_je_n/2)\quad\mbox{in}~\cD^{\varepsilon_j}_i
		$$
		in \eqref{EL_eps}, where $\xi_1(\cdot-\varepsilon_je_n/2)$ and $\xi_2(\cdot+\varepsilon_je_n/2)$ are extended by zero  outside the strips. Then $\zeta_+=\xi_i(\cdot\mp\varepsilon_je_n/2)$ on $\partial\cD^{\varepsilon_j}_i$. After the change of variables $x\mapsto x\pm\varepsilon_je_n/2$ in the integrals involving $\xi_i$ and $\xi_-$, \eqref{EL_eps} reads as
		\begin{align*}
		0&=\int_K\nabla u^{\varepsilon_j}_+\cdot\nabla\xi_0+\sum_{i=1}^2\int_{U^\delta_i}\nabla u^{\varepsilon_j}_+(\cdot\pm\varepsilon_je_n/2)\cdot\nabla\xi_i\\
		&\quad+k\sum_{i=1}^2\int_{\cD^0_i}\nabla u^{\varepsilon_j}_-(\cdot\pm\varepsilon_je_n/2)\cdot\nabla\xi_-\\
		&\quad+\gamma^{-1}\sum_{i=1}^2\int_{\partial\cD^0_i\setminus B_{2\delta}}\big(u^{\varepsilon_j}_+-u^{\varepsilon_j}_-\big)(\cdot\pm\varepsilon_je_n/2)\,(\xi_+-\xi_-).
		\end{align*}
		Here, the boundary integrals are over $\partial\cD^0_i\setminus B_{2\delta}$ since $\xi_+-\xi_-=0$ in $B_{2\delta}$. Taking $j\to\infty$ and using the convergences above, we obtain $\mathcal E(u^*,\xi)=0$.

		Next, we show that \eqref{weak_touching} holds for $u^*$. Let $\eta\in\mathcal V_0$ with $|\eta|\le M$. For $\delta\in(0,1/4)$, we take the logarithmic cutoff function
		$$
		\chi_\delta(x):=\min\Big\{1,\max\Big\{0,\frac{\ln|x|-2\ln\delta}{-\ln\delta}\Big\}\Big\},
		$$
		which is equal to $0$ in $B_{\delta^2}$ and to $1$ outside $B_\delta$. Then the function $\eta_\delta:=\chi_\delta\eta$ belongs to $\mathcal V_0$ and vanishes in $B_{\delta^2}$, so that $\mathcal E(u^*,\eta_\delta)=0$. Since $|\nabla\chi_\delta(x)|=(|x||\ln\delta|)^{-1}$ in $B_\delta\setminus\overline{B_{\delta^2}}$, $|\eta|\le M$, and $n\ge2$, we have
		$$
		\int_{\widetilde\Omega^0}|\eta_+|^2|\nabla\chi_\delta|^2+\int_{\cD^0}|\eta_-|^2|\nabla\chi_\delta|^2\le\frac{CM^2}{(\ln\delta)^2}\int_{\delta^2}^{\delta}r^{n-3}\,dr\le\frac{CM^2}{|\ln\delta|}.
		$$
		From this and $\nabla(\eta-\eta_\delta)_\pm=(1-\chi_\delta)\nabla\eta_\pm-\eta_\pm\nabla\chi_\delta$, we obtain
		$$
		I[\eta-\eta_\delta]\le C\int_{B_{\delta}}\big(|\nabla\eta_+|^2+|\nabla\eta_-|^2\big)+\frac{CM^2}{|\ln\delta|}+C\int_{\partial\cD^0\cap B_{\delta}}|\eta_+-\eta_-|^2,
		$$
		which goes to zero as $\delta\to0$. Since
		$$
		|\mathcal E(u^*,\eta-\eta_\delta)|\le (I[u^*])^{1/2}(I[\eta-\eta_\delta])^{1/2},
		$$
		we obtain $\mathcal E(u^*,\eta)=0$. For general $\eta\in\mathcal V_0$, we apply this to
		$$
		T_M\eta:=\max\{-M,\min\{\eta,M\}\},
		$$
		which satisfies $I[\eta-T_M\eta]\to0$ as $M\to\infty$, because $\nabla(\eta-T_M\eta)_\pm$ vanishes on $\{|\eta_\pm|\le M\}$, and the jump of $\eta-T_M\eta$ across $\partial\cD^0$ is bounded by $|\eta_+-\eta_-|$ and goes to zero pointwise. Hence, $u^*$ is a global solution with boundary data $\varphi$, and by the uniqueness in Lemma~\ref{lemma_touching}~(b), we conclude that $u^*\equiv u^0$. Since the limit does not depend on the subsequence, the whole family $\{u^\varepsilon\}$ converges as stated, and \eqref{uniform_holder_inside} for $\varepsilon=0$ follows from \eqref{uniform_holder}. 
        The lemma is proved.
	\end{proof}
\begin{remark}
    \label{rem2.3}
		As a consequence of Lemma \ref{lemma_convergence}, $u^\varepsilon_-(0',\varepsilon/2)$ and $u^\varepsilon_-(0',-\varepsilon/2)$ converge, as $\varepsilon\to0$, to the limits of $u^0_-$ at the origin from $\cD^0_1$ and from $\cD^0_2$, respectively. If $\varphi$ is symmetric, then these two limits coincide, and denoting their common value by $u^0_-(0)$, we have $g^\varepsilon(0')\to g^0(0')=u^0_-(0)$, where $g^\varepsilon$ is given by \eqref{def_g} for $u^\varepsilon$.
\end{remark}

	\subsection{Local gradient estimates}

	For $|x_0'|+4r\le1/2$ and a function $g=g(x')$ on $B'_{4r}(x_0')$, we consider the local problem in the narrow region:
	\begin{equation}\label{robin_local}
	\left\{
	\begin{aligned}
	&\Delta u=0\quad &&\mbox{in}~\Omega_{x_0,2r}\\
	&u+\gamma\partial_\nu u=g\quad &&\mbox{on}~(\Gamma_+\cup\Gamma_-)\cap\partial\Omega_{x_0,2r},
	\end{aligned}
	\right.	
	\end{equation}
	where $\nu$ points upward on $\Gamma_+$ and downward on $\Gamma_-$. As in \eqref{def_g}, the same function $g$ of $x'$ is prescribed on $\Gamma_+$ and $\Gamma_-$. We recall the local gradient estimate from \cite{DongYangZhu-finite}.
	
	\begin{theorem}[\cite{DongYangZhu-finite}*{Theorem 3.1}]\label{thm_local_gradient}
		Let $\beta\in(0,1)$. There exist positive constants $r_0\le1/16$ and $C$, depending only on $n$, $\gamma$, and $\beta$, such that the following holds. Let $\varepsilon\in[0,1/4)$ and $x_0'\in\bR^{n-1}$ satisfy $0<r:=\frac14(\varepsilon+|x_0'|^2)^{1/2}<r_0$, let $g\in C^\beta(\overline{B'_{4r}(x_0')})$, and let $u\in H^1(\Omega_{x_0,2r})$ be a weak solution of \eqref{robin_local}. Then
		\begin{equation}\label{local_gradient}
		\begin{aligned}
			&r\|\nabla u\|_{L^\infty(\Omega_{x_0,r})}+r^{1+\beta}[\nabla u]_{C^\beta(\Omega_{x_0,r})}\\
			&\le C\Big(\|u-g(0')\|_{L^\infty(\Omega_{x_0,2r})}+r^\beta[g]_{C^\beta(B'_{4r}(x_0'))}\Big).
		\end{aligned}		
		\end{equation}
	\end{theorem}
	
	\section{The zeroth spherical harmonic mode}\label{sec_zero_mode}

	From now on, we assume $\gamma>2/n$, so that $0<\alpha_0<1$, and we fix $\beta:=(1+\alpha_0)/2\in(\alpha_0,1)$. In this section, we study the vertical average of a symmetric solution in the narrow region. The idea of reducing the problem in the narrow region to an equation for the vertical average goes back to \cite{DLY}, where it was used for the insulated conductivity problem. Since the solution is symmetric, its average is radial, that is, it only contains the zeroth spherical harmonic mode in $x'$.

	\subsection{The averaged equation}
	
	Throughout this subsection, let $\varepsilon\in[0,1/4)$ and $r_1\in(0,1/2]$, let $g\in C^\beta(B'_{r_1})$ be radial, and let $u_+\in H^1(\Omega_{r_1})$ be a symmetric weak solution of
	\begin{equation}\label{problem_narrow}
	\left\{
	\begin{aligned}
	&\Delta u_+=0\quad &&\mbox{in}~\Omega_{r_1}\\
	&u_++\gamma\partial_\nu u_+=g\quad &&\mbox{on}~(\Gamma_+\cup\Gamma_-)\cap\partial\Omega_{r_1},
	\end{aligned}
	\right.
	\end{equation}
	where $\nu$ points upward on $\Gamma_+$ and downward on $\Gamma_-$. By the local $W^{1,p}$ estimates for the Robin problem (see \cite{DongLi21}), Morrey's inequality, and the $C^{1,\beta}$ estimate for the Neumann problem (see \cite{Lieberman87}*{Theorem 1.2}), $u_+$ is $C^1$ up to $(\Gamma_+\cup\Gamma_-)\cap\partial\Omega_{r_1}$ away from the origin. We denote the height of the narrow region and the area element of $\Gamma_\pm$ by
	$$
		\delta(|x'|):=\varepsilon+h_1(x')-h_2(x')\quad\mbox{and}\quad J(|x'|):=\big(1+|\nabla h_1(x')|^2\big)^{1/2}.
	$$
	Explicitly, $\delta(r)=\varepsilon+2-2\sqrt{1-r^2}$ and $J(r)=(1-r^2)^{-1/2}$.

	As in \cite{DongYangZhu-finite}*{Section 4}, we flatten the narrow region by the change of variables
	\begin{equation}\label{x_to_y_new}
		\left\{
		\begin{aligned}
			y'&=x',\\
			y_n&=2\Big(\frac{x_n-h_2(x')+\varepsilon/2}{\varepsilon+h_1(x')-h_2(x')}-\frac12\Big).
		\end{aligned}
		\right.
	\end{equation}
	Compared with \cite{DongYangZhu-finite}, we use the factor $2$ instead of $2\varepsilon$ in the definition of $y_n$ to accommodate the case $\varepsilon=0$.  When $\varepsilon=0$, we also assume $x'\neq 0$. Thus, for any $\varepsilon\in[0,1/4)$, the map \eqref{x_to_y_new} sends $\Omega_{r_1}\setminus\{x'=0\}$ onto $(B'_{r_1}\setminus\{0'\})\times(-1,1)$. Let $v(y):=u_+(x)$. Then $v$ satisfies
	\begin{equation}\label{equation_v_new}
		\left\{
		\begin{aligned}
			-\partial_i(a^{ij}\partial_jv)&=0&&\mbox{in}~(B'_{r_1}\setminus\{0'\})\times(-1,1),\\
			2\gamma^{-1}Jv+a^{nj}\partial_jv&=2\gamma^{-1}Jg&&\mbox{on}~\{y_n=1\},\\
			2\gamma^{-1}Jv-a^{nj}\partial_jv&=2\gamma^{-1}Jg&&\mbox{on}~\{y_n=-1\},
		\end{aligned}
		\right.
	\end{equation}
	where $(a^{ij})=2(\partial_xy)(\partial_xy)^t/\det(\partial_xy)$.
	The upper left $(n-1)\times(n-1)$ block of $(a^{ij})$ is $\delta I_{n-1}$, and since $h_2=-h_1$, we have
	\begin{equation}\label{a_in_new}
		a^{in}=a^{ni}=-2\partial_ih_2-(y_n+1)\partial_i(h_1-h_2)=-2y_n\partial_ih_1\quad\mbox{for}~i=1,\ldots,n-1.
	\end{equation}
	We denote the vertical average of $v$ by
	$$
		\bar u(y'):=\fint_{-1}^1v(y',y_n)\,dy_n.
	$$
	Since $y_n$ is linear in $x_n$, $\bar u(x')$ is the average of $u_+$ over the vertical segment of $\Omega_{r_1}$ through $x'$. Since $u_+$ is symmetric, $\bar u$ is radial and $v(y',-1)=v(y',1)$. We define $q$ to be the difference between the boundary value of $v$ and its average:
	$$
		q(r):=v(y',1)-\bar u(y'),\quad|y'|=r.
	$$

	Averaging \eqref{equation_v_new} in $y_n$ and using the boundary conditions, we obtain
	\begin{align*}
		\dv(\delta\nabla\bar u)&=-\frac12(a^{nj}\partial_jv)(y',1)+\frac12(a^{nj}\partial_jv)(y',-1)-\sum_{i=1}^{n-1}\partial_i\big(\overline{a^{in}\partial_nv}\big)\\
		&=\gamma^{-1}J\big(v(y',1)-g\big)+\gamma^{-1}J\big(v(y',-1)-g\big)-\sum_{i=1}^{n-1}\partial_i\big(\overline{a^{in}\partial_nv}\big),
	\end{align*}
	where $\overline{a^{in}\partial_nv}$ denotes the vertical average of $a^{in}\partial_nv$. By \eqref{a_in_new} and an integration by parts in $y_n$,
	$$
	\overline{a^{in}\partial_nv}=-2\partial_ih_1\fint_{-1}^1y_n\partial_nv\,dy_n=-2q\,\partial_ih_1.
	$$
	Since $v(y',\pm1)=\bar u+q$, it follows that
	\begin{equation}\label{averaged_div}
		\dv\big(\delta\nabla\bar u-2q\nabla h_1\big)=2\gamma^{-1}J(\bar u+q-g).
	\end{equation}

	Next, we write \eqref{averaged_div} for the radial function $W:=\bar u-g(0')$. Using $2\nabla h_1(y')=\delta'(|y'|)\,y'/|y'|$ and separating the leading part $(\varepsilon+r^2)W'$ of $\delta W'$, we obtain the following counterpart of \cite{DongYangZhu-finite}*{Lemma 4.1} for symmetric solutions.
	
	\begin{lemma}\label{lemma_averaged}
		Let $r_0$ be the constant in Theorem~\ref{thm_local_gradient}, and let $r_1\in(0,8r_0]$ and $\varepsilon\in[0,r_1^2/16]$. Let $g\in C^\beta(B'_{r_1})$ be radial, and let $u_+\in H^1(\Omega_{r_1})$ be a symmetric weak solution of \eqref{problem_narrow} such that
		\begin{equation}\label{coarse}
			\|u_+\|_{L^\infty(\Omega_{r_1})}+\|g\|_{C^\beta(B'_{r_1})}\le1.
		\end{equation}
		Let $\bar u$ and $q$ be as above. Then $W(r):=\bar u(r)-g(0')$ satisfies
		\begin{equation}\label{averaged_eq}
			\big(r^{n-2}((\varepsilon+r^2)W'-F)\big)'=r^{n-2}\big(2\gamma^{-1}W+G\big)\quad\mbox{in}~(0,r_1),
		\end{equation}
		where
		$$
			F:=(\varepsilon+r^2-\delta)W'+\delta'q\quad\mbox{and}\quad G:=2\gamma^{-1}\big((J-1)W+Jq-J(g-g(0'))\big).
		$$
		Moreover, for $r\in(0,r_1/4)$,
		\begin{equation}\label{FG_bounds}
			|F(r)|\le Cr(\varepsilon+r^2)^{1/2}\quad\mbox{and}\quad|G(r)|\le C(\varepsilon+r^2)^{1/2}+Cr^\beta,
		\end{equation}
		where $C$ depends only on $n$ and $\gamma$. Moreover, when $\varepsilon>0$, we have $W'(r)\to0$ as $r\to0$.
	\end{lemma}
	
	\begin{proof}
		For radial functions, \eqref{averaged_div} reads
		$$
		\big(r^{n-2}(\delta W'-\delta'q)\big)'=2\gamma^{-1}r^{n-2}J\big(W+q-(g-g(0'))\big),
		$$
		which is \eqref{averaged_eq} by the definitions of $F$ and $G$.
		
		Next, as in the proof of \cite{DongYangZhu-finite}*{Lemma 5.5}, we show that
		\begin{equation}\label{gradient_narrow}
			|\nabla u_+(x)|\le\frac{C}{(\varepsilon+|x'|^2)^{1/2}}\quad\mbox{in}~\Omega_{r_1/4}.
		\end{equation}
		Let $x_0'\in B'_{r_1/4}$, with $x_0'\neq0'$ when $\varepsilon=0$, and let $\rho:=\frac14(\varepsilon+|x_0'|^2)^{1/2}$. Then $4\rho<r_1/2\le4r_0$ and $|x_0'|+4\rho<r_1$. Therefore, $u_+$ is a weak solution of \eqref{robin_local} in $\Omega_{x_0,2\rho}$, and by the estimate \eqref{local_gradient} with $r=\rho$ and \eqref{coarse},
		$$
		\rho\|\nabla u_+\|_{L^\infty(\Omega_{x_0,\rho})}\le C\Big(\|u_+-g(0')\|_{L^\infty(\Omega_{x_0,2\rho})}+\rho^\beta[g]_{C^\beta(B'_{4\rho}(x_0'))}\Big)\le C.
		$$

		For $0<r<1/2$, we have
		$$
\varepsilon+r^2\le\delta\le\varepsilon+2r^2,\quad0\le\delta'\le3r,\quad|\varepsilon+r^2-\delta|\le Cr^4,\quad|J-1|\le Cr^2.
		$$
		For $r\in(0,r_1/4)$, \eqref{gradient_narrow} gives $|q|\le\delta\sup|\partial_{x_n}u_+|\le C(\varepsilon+r^2)^{1/2}$. Since $u_+$ is even in $x_n$, differentiating $\delta\bar u$ in $r$ and using the definition of $q$ gives
		$$
		 \delta\bar u'=\delta W'=\int_{-\delta/2}^{\delta/2}\partial_ru_+(r,x_n)\,dx_n+\delta'q,
		$$
		where $u_+(r,x_n)$ denotes the value of $u_+$ at the points with $|x'|=r$. Hence $|W'|\le C(\varepsilon+r^2)^{-1/2}$. Since $|W|\le1$ and $|g(x')-g(0')|\le|x'|^\beta$ by \eqref{coarse}, these bounds yield \eqref{FG_bounds}.

		Finally, when $\varepsilon>0$, the map \eqref{x_to_y_new} is smooth up to $\Gamma_\pm$ so that $v$ is $C^1$ in $B'_{r_1}\times[-1,1]$ and $\bar u\in C^1(B'_{r_1})$. Since $\bar u$ is radial, we have $\nabla\bar u(0')=0$, which gives $W'(r)\to0$ as $r\to0$.
	\end{proof}
	
	\subsection{Radial solutions}

	The homogeneous part of \eqref{averaged_eq} is $$(r^{n-2}(\varepsilon+r^2)V')'-2\gamma^{-1}r^{n-2}V,$$ which equals $r^{n-2}(\varepsilon+r^2)L_0V$ with
	$$
	L_0V:=V''+\Big(\frac{n-2}{r}+\frac{2r}{\varepsilon+r^2}\Big)V'-\frac{2}{\gamma(\varepsilon+r^2)}V.
	$$
	When $\varepsilon=0$, the homogeneous solutions are $r^{\alpha_0}$ and $r^{-(n-1)-\alpha_0}$. When $\varepsilon>0$, the homogeneous solution which is regular at the origin is comparable to $(\varepsilon+r^2)^{\alpha_0/2}$.

	\begin{lemma}\label{lemma_profile}
		Let $\varepsilon\in(0,1/4)$. There exists a unique homogeneous solution $\psi_\varepsilon\in C^1([0,\infty))\cap C^2((0,\infty))$, that is, a solution of $L_0\psi_\varepsilon=0$ in $(0,\infty)$, such that $\psi_\varepsilon(0)=\varepsilon^{\alpha_0/2}$ and $\psi_\varepsilon'(0)=0$. Moreover, for $r>0$,
		\begin{equation}\label{psi_bounds}
			(\varepsilon+r^2)^{\alpha_0/2}\le\psi_\varepsilon(r)\le e^{\alpha_0/2}(\varepsilon+r^2)^{\alpha_0/2},
		\end{equation}
		and $\psi_\varepsilon$ is increasing. With $\psi_0(r):=r^{\alpha_0}$, \eqref{psi_bounds} and the monotonicity also hold for $\varepsilon=0$.
	\end{lemma}

	\begin{proof}
		The problem for $\psi_\varepsilon$ is equivalent to the integral equation
		$$
		\psi_\varepsilon(r)=\varepsilon^{\alpha_0/2}+\frac{2}{\gamma}\int_0^r\frac{1}{t^{n-2}(\varepsilon+t^2)}\int_0^t\tau^{n-2}\psi_\varepsilon(\tau)\,d\tau\,dt,
		$$
		which has a unique continuous solution by Picard's iteration. It follows that $\psi_\varepsilon$ is positive and increasing.

		 To prove \eqref{psi_bounds}, we compare $\psi_\varepsilon$ with $\omega(r):=(\varepsilon+r^2)^{\alpha_0/2}$. Since
		$$
		\omega'=\alpha_0r(\varepsilon+r^2)^{\alpha_0/2-1}\quad\mbox{and}\quad \omega''=\alpha_0(\varepsilon+r^2)^{\alpha_0/2-1}+\alpha_0(\alpha_0-2)r^2(\varepsilon+r^2)^{\alpha_0/2-2},
		$$
		and $2/\gamma=\alpha_0(\alpha_0+n-1)$, we have
		$$
		L_0\omega=-\alpha_0^2\varepsilon(\varepsilon+r^2)^{\alpha_0/2-2}\le0
		$$
		(see also the proof of \cite{DongYangZhu-finite}*{Lemma 5.4}). Let $P(r):=r^{n-2}(\varepsilon+r^2)$. Since
		$$
		\big(P(\psi_\varepsilon'\omega-\psi_\varepsilon \omega')\big)'=-P\psi_\varepsilon L_0\omega=\alpha_0^2\varepsilon r^{n-2}(\varepsilon+r^2)^{\alpha_0/2-1}\psi_\varepsilon
		$$
		and $P(\psi_\varepsilon'\omega-\psi_\varepsilon \omega')$ vanishes at $r=0$, we get
		\begin{equation}\label{ratio_derivative}
			P\omega^2\Big(\frac{\psi_\varepsilon}{\omega}\Big)'=\alpha_0^2\varepsilon\int_0^r\tau^{n-2}(\varepsilon+\tau^2)^{\alpha_0/2-1}\psi_\varepsilon(\tau)\,d\tau\ge0\quad\mbox{in}~(0,\infty).
		\end{equation}
		Hence $\psi_\varepsilon/\omega$ is nondecreasing, which gives the lower bound in \eqref{psi_bounds}, since $\psi_\varepsilon(0)=\omega(0)$. Next, since $\psi_\varepsilon/\omega$ is nondecreasing, $n\ge2$, and $\alpha_0<1$, the integral in \eqref{ratio_derivative} is bounded by
		$$
		\frac{\psi_\varepsilon(r)}{\omega(r)}\,r^{n-2}\int_0^r(\varepsilon+\tau^2)^{\alpha_0-1}\,d\tau\le\varepsilon^{\alpha_0-1}r^{n-1}\frac{\psi_\varepsilon(r)}{\omega(r)}.
		$$
		Therefore,
		$$
		\Big(\ln\frac{\psi_\varepsilon}{\omega}\Big)'\le\alpha_0^2\varepsilon^{\alpha_0}r(\varepsilon+r^2)^{-1-\alpha_0}\quad\mbox{in}~(0,\infty),
		$$
		and integrating this inequality over $(0,r)$, we obtain
		$$
		\ln\frac{\psi_\varepsilon(r)}{\omega(r)}\le\frac{\alpha_0}{2}\varepsilon^{\alpha_0}\big(\varepsilon^{-\alpha_0}-(\varepsilon+r^2)^{-\alpha_0}\big)\le\frac{\alpha_0}{2},
		$$
		which is the upper bound in \eqref{psi_bounds}.
		The assertions for $\psi_0$ are clear.
	\end{proof}

	Next, we decompose a bounded solution of \eqref{averaged_eq} into a multiple of the homogeneous solution $\psi_\varepsilon$ and a remainder, with bounds independent of $\varepsilon$. Since $\alpha_0<\beta<1$, the remainder term $p$ below is of lower order than $r^{\alpha_0}$ when $\varepsilon=0$.

	\begin{lemma}\label{lemma_decomposition}
		Let $\varepsilon\in[0,1/4)$, $r_1\in(0,1/2]$, and let $W\in C^1((0,r_1))$ be a bounded solution of \eqref{averaged_eq} for some continuous functions $F$ and $G$ satisfying \eqref{FG_bounds} for $r\in(0,r_1)$. When $\varepsilon>0$, we also assume that $W'(r)\to0$ as $r\to0$. Then there exists a constant $\kappa$, which may depend on $\varepsilon$, such that
		$$
			W=\kappa\psi_\varepsilon+p\quad\mbox{in}~(0,r_1),
		$$
		where
		$$
			|p(r)|\le C(r+r^\beta)\quad\mbox{for}~r\in(0,r_1),
		$$
		and $C$ depends only on $n$ and $\gamma$.
	\end{lemma}

	\begin{proof}
		We write $\psi=\psi_\varepsilon$ and $P(r)=r^{n-2}(\varepsilon+r^2)$, and use the method of reduction of order as in the proof of \cite{DongYangZhu-finite}*{Theorem 1.2}. Let
		$$
		B(t):=\psi(t)t^{n-2}F(t)-\int_0^t\psi'(s)s^{n-2}F(s)\,ds+\int_0^t\psi(s)s^{n-2}G(s)\,ds
		$$
		and
		$$
		p(r):=\psi(r)\int_0^r\frac{B(t)}{\psi^2(t)P(t)}\,dt.
		$$
		Since $(P\psi')'=2\gamma^{-1}r^{n-2}\psi$, a direct computation shows that $p$ satisfies \eqref{averaged_eq}. By Lemma~\ref{lemma_profile}, $\psi$ is positive and increasing in $(0,\infty)$, and thus \eqref{FG_bounds} gives 
		$$|B(t)|\le C\psi(t)t^{n-1}((\varepsilon+t^2)^{1/2}+t^\beta).$$ 
		By \eqref{psi_bounds}, we also have
		$$
		\frac{\psi(r)}{\psi(t)}\le C\Big(\frac{\varepsilon+r^2}{\varepsilon+t^2}\Big)^{\alpha_0/2}\quad\mbox{for}~0<t<r.
		$$
		  By the bound of $B$ above and the definition of $P$,
		$$
		\frac{|B(t)|}{\psi^2(t)P(t)}\le\frac{Ct\big((\varepsilon+t^2)^{1/2}+t^\beta\big)}{\psi(t)(\varepsilon+t^2)}.
		$$
		Combining these two bounds with $t\le(\varepsilon+t^2)^{1/2}$, we get
		$$
		|p(r)|\le C(\varepsilon+r^2)^{\alpha_0/2}\int_0^r(\varepsilon+t^2)^{-\alpha_0/2}\big(1+t^{\beta-1}\big)\,dt\le C(r+r^\beta).
		$$
		For the last inequality, we split the integral at $\min\{r,\sqrt\varepsilon\}$ and use $\alpha_0<\beta<1$.

		Note that $W-p$ is bounded and satisfies the homogeneous equation
		$$
		\big(r^{n-2}(\varepsilon+r^2)(W-p)'\big)'=2\gamma^{-1}r^{n-2}(W-p)\quad\mbox{in}~(0,r_1).
		$$
		Its solutions are spanned by the homogeneous solution $\psi$ and $$
		\psi_2(r):=\psi(r)\int_r^{r_1}\frac{dt}{\psi^2(t)P(t)}.
		$$
         We show that no term involving $\psi_2$ appears, that is, $W-p=\kappa\psi$ for some constant $\kappa$. When $\varepsilon=0$, we have $\psi(r)=r^{\alpha_0}$ and $P(r)=r^n$, and a direct computation gives $\psi_2(r) \to \infty$ as $r \to 0$. Thus the claim follows, since $W-p$ and $\psi$ are bounded near $r=0$.

		When $\varepsilon>0$, the function $\psi_2$ is bounded near $r=0$ if $n=2$, and we use the derivatives instead. Since $\psi$ is positive and increasing, for $r\in(0,r_1)$, we have
		$$
		0\le P(r)\psi'(r)=2\gamma^{-1}\int_0^r\tau^{n-2}\psi(\tau)\,d\tau\le2\gamma^{-1}r^{n-1}\psi(r_1)
		$$
		and
		$$
		\int_r^{r_1}\frac{dt}{\psi^2(t)P(t)}\le\varepsilon^{-1-\alpha_0}\int_r^{r_1}t^{2-n}\,dt\le\varepsilon^{-1-\alpha_0}r_1r^{2-n}.
		$$
		Therefore,
		$$
		P(r)\psi_2'(r)=P(r)\psi'(r)\int_r^{r_1}\frac{dt}{\psi^2(t)P(t)}-\frac{1}{\psi(r)}\to-\varepsilon^{-\alpha_0/2}\neq0\quad\mbox{as}~r\to0.
		$$
		On the other hand,
		$$
		P(r)p'(r)=P(r)\psi'(r)\frac{p(r)}{\psi(r)}+\frac{B(r)}{\psi(r)}\to0\quad\mbox{as}~r\to0,
		$$
		because $B(r)\to0$ as $r\to0$ by the bound of $B$ above. Since also $P(r)W'(r)\to0$ and $P(r)\psi'(r)\to0$ as $r\to0$, the claim follows in this case as well.
	\end{proof}

	\subsection{The leading coefficient}

	Let $\varepsilon=0$, and let $u$ be a symmetric local solution in $B_R$ such that, for some $r_1\in(0,8r_0]$ with $\Omega^0_{r_1}\subset B_R$, $u$ satisfies the assumptions of Lemma~\ref{lemma_averaged} in $\Omega^0_{r_1}$. By Lemmas~\ref{lemma_averaged} and \ref{lemma_decomposition}, we have 
	$$\bar u(r)-g(0')=\kappa r^{\alpha_0}+p(r),$$
	 where $|p(r)|\le C(r+r^\beta)=o(r^{\alpha_0})$ as $r\to0$. Hence the coefficient $\kappa$ of the homogeneous solution $\psi_0=r^{\alpha_0}$ is determined by $u$, and we define
	\begin{equation}\label{def_kappa}
		\kappa(u):=\lim_{r\to0}r^{-\alpha_0}\big(\bar u(r)-g(0')\big).
	\end{equation}
	Clearly, $\kappa$ is linear in $u$, and $\kappa(u)=0$ if $u$ is constant. By linearity, the limit in \eqref{def_kappa} exists whenever $u/C_0$ satisfies the assumptions of Lemma~\ref{lemma_averaged}, in particular the normalization \eqref{coarse}, for some constant $C_0>0$. We next show that this is the case for every symmetric local solution in $B_R$, and that $\kappa(u)$ is controlled by the solution on an annulus away from the origin.

	\begin{lemma}\label{lemma_kappa}
		Let $\varepsilon=0$, $0<\rho_1<\rho_2<R\le1/2$, and $\cA:=B_{\rho_2}\setminus\overline{B_{\rho_1}}$. Then for any symmetric local solution $u$ in $B_R$, the limit in \eqref{def_kappa} exists, and
		$$
			|\kappa(u)|\le C\|u\|_{L^2(\cA)},
		$$
		where $C$ depends only on $n$, $k$, $\gamma$, $R$, $\rho_1$, and $\rho_2$.
	\end{lemma}

	\begin{proof}
		Fix $s:=(\rho_1+\rho_2)/2$. In the proof, $C$ denotes a constant depending only on $n$, $k$, $\gamma$, $R$, $\rho_1$, and $\rho_2$. If $\|u\|_{L^2(\cA)}=0$, then $u=0$ in $B_s$ by the maximum principle in Lemma~\ref{lemma_touching}~(c), and $\kappa(u)=0$. Otherwise, since $\kappa$ is linear, we may assume without loss of generality that $\|u\|_{L^2(\cA)}=1$.

		\textbf{Step 1:} Boundedness. In $\cA$, the interfaces $\partial\cD^0_1$ and $\partial\cD^0_2$ are smooth and disjoint, and $\cA\cap\widetilde\Omega^0$, $\cA\cap\cD^0_1$, and $\cA\cap\cD^0_2$ are Lipschitz domains. Let $\eta\in C^\infty_c(\cA)$, $p\ge2$, and $N>0$, and let $T_Nu:=\max\{-N,\min\{u,N\}\}$. Since $t\mapsto|T_Nt|^{p-2}t$ is Lipschitz and the traces of $u_\pm$ on $\partial\cD^0\cap\cA$ are square integrable, the function $\eta^2|T_Nu|^{p-2}u$, extended by zero, belongs to $\mathcal V_0(B_R)$. We test \eqref{weak_local} with this function. Since $t\mapsto|T_Nt|^{p-2}t$ is nondecreasing, the interface term
		$$
		\gamma^{-1}\int_{\partial\cD^0\cap\cA}\eta^2(u_+-u_-)\big(|T_Nu_+|^{p-2}u_+-|T_Nu_-|^{p-2}u_-\big)
		$$
		is nonnegative. Moreover,
		$$
		\nabla u_\pm\cdot\nabla\big(|T_Nu_\pm|^{p-2}u_\pm\big)\ge|T_Nu_\pm|^{p-2}|\nabla u_\pm|^2.
		$$
		Therefore, by Young's inequality,
		$$
		\int_{\cA}\eta^2|T_Nu|^{p-2}|\nabla u|^2\le C\int_{\cA}|\nabla\eta|^2|T_Nu|^{p-2}u^2,
		$$
		where $C$ depends only on $k$. Since the gradient of $|T_Nu|^{p/2-1}u$ is bounded by $\frac p2|T_Nu|^{p/2-1}|\nabla u|$, by the Sobolev inequality applied to $\eta|T_Nu|^{p/2-1}u$ in each phase and by letting $N\to\infty$, we obtain
		$$
		\big\|\eta|u|^{p/2}\big\|_{L^{2\chi}(\cA)}\le Cp\big\|(|\eta|+|\nabla\eta|)|u|^{p/2}\big\|_{L^2(\cA)},
		$$
		provided that the right-hand side is finite, where $\chi:=n/(n-2)$ when $n\ge3$ and $\chi:=2$ when $n=2$. By the standard Moser iteration, we obtain that $|u|\le C\|u\|_{L^2(\cA)}$ in a neighborhood of $\partial B_s$. By the maximum principle in Lemma~\ref{lemma_touching}~(c) applied to $u$ in $B_s$, we have $|u|\le C$ in $B_s$.

		\textbf{Step 2:} The assumptions of Lemma~\ref{lemma_averaged}. Let $\tau:=s/8$. On $\partial\cD^0_i\cap B_s$, we have $|\partial_\nu u_-|=(k\gamma)^{-1}|u_+-u_-|\le C$. By the local $W^{1,p}$ estimates for the Neumann problem (see \cite{DongLi21}) and Morrey's inequality, $[u_-]_{C^\beta(\cD^0_i\cap B_{2\tau})}\le C$, so that
		$$
		|g(0')|+[g]_{C^\beta(B'_\tau)}\le C.
		$$
		Let $r_1:=\min\{\tau,8r_0\}$, where $r_0$ is the constant in Theorem~\ref{thm_local_gradient}. By \eqref{weak_local} with $\eta_-=0$, $u_+$ is a weak solution of \eqref{problem_narrow} in $\Omega^0_{r_1}$ with $g$ given by \eqref{def_g}. By Step 1 and the bound above, there is a constant $C_0$ such that $u/C_0$ satisfies the assumptions of Lemma~\ref{lemma_averaged} in $\Omega^0_{r_1}$.

		\textbf{Step 3:} Conclusion. Applying Lemmas~\ref{lemma_averaged} and \ref{lemma_decomposition} to $u/C_0$, we obtain
		$$
		\bar u(r)-g(0')=\kappa r^{\alpha_0}+p(r),\quad|p(r)|\le C(r+r^\beta)\quad\mbox{for}~r\in(0,r_1/4).
		$$
		In particular, the limit in \eqref{def_kappa} exists and equals $\kappa$. Taking $r=r_1/8$, we get
		$$
		|\kappa(u)|\le(r_1/8)^{-\alpha_0}\big(|\bar u(r_1/8)|+|g(0')|+|p(r_1/8)|\big)\le C.
		$$
		The lemma is proved.
	\end{proof}

	\section{A local solution}\label{sec_local}

\begin{figure}[tb]
		\centering
		\begin{tikzpicture}[x=2.1cm,y=2.1cm,>=latex,font=\small]
			\def\Rc{1.428571}
			\pgfmathsetmacro{\ang}{asin(0.35)}
			\begin{scope}
				\clip (0,0) circle (1);
				\fill[black!12] (0,\Rc) circle (\Rc);
				\fill[black!12] (0,-\Rc) circle (\Rc);
				\draw[dashed] (0,\Rc) circle (\Rc);
				\draw[dashed] (0,-\Rc) circle (\Rc);
			\end{scope}
			\draw (0,0) circle (1);
			\draw[line width=1.6pt] (-\ang:1) arc[start angle=-\ang,end angle=\ang,radius=1];
			\draw[line width=1.6pt] (180-\ang:1) arc[start angle=180-\ang,end angle=180+\ang,radius=1];
			\fill (0,0) circle (0.02);
			\node at (0,0.62) {$\cD^0_1\cap B_R$};
			\node at (0,-0.62) {$\cD^0_2\cap B_R$};
			\draw (0.94,0) -- (1.25,0) node[right] {$w_+=1$};
			\draw (-0.94,0) -- (-1.25,0) node[left] {$w_+=1$};
			\draw (0,1) -- (0,1.18) node[above] {$w_-=0$};
			\draw (0,-1) -- (0,-1.18) node[below] {$w_-=0$};
			\draw (0.6,{\Rc-sqrt(\Rc*\Rc-0.36)}) -- (1.1,0.55) node[right] {$\Gamma_+$};
			\draw (0.6,{-\Rc+sqrt(\Rc*\Rc-0.36)}) -- (1.1,-0.55) node[right] {$\Gamma_-$};
			\draw (-0.7071,0.7071) -- (-0.95,0.95) node[above left] {$\partial B_R$};
			\draw[->] (-1.45,-1.05) -- (-1.25,-1.05) node[right] {$x'$};
			\draw[->] (-1.45,-1.05) -- (-1.45,-0.85) node[above] {$x_n$};
		\end{tikzpicture}
		\caption{The local solution $w$ equals $1$ on the thick arcs $\partial B_R\cap\widetilde\Omega^0$ and $0$ on the rest of $\partial B_R$, and satisfies the transmission conditions on the dashed interfaces.}
		\label{fig_local}
	\end{figure}
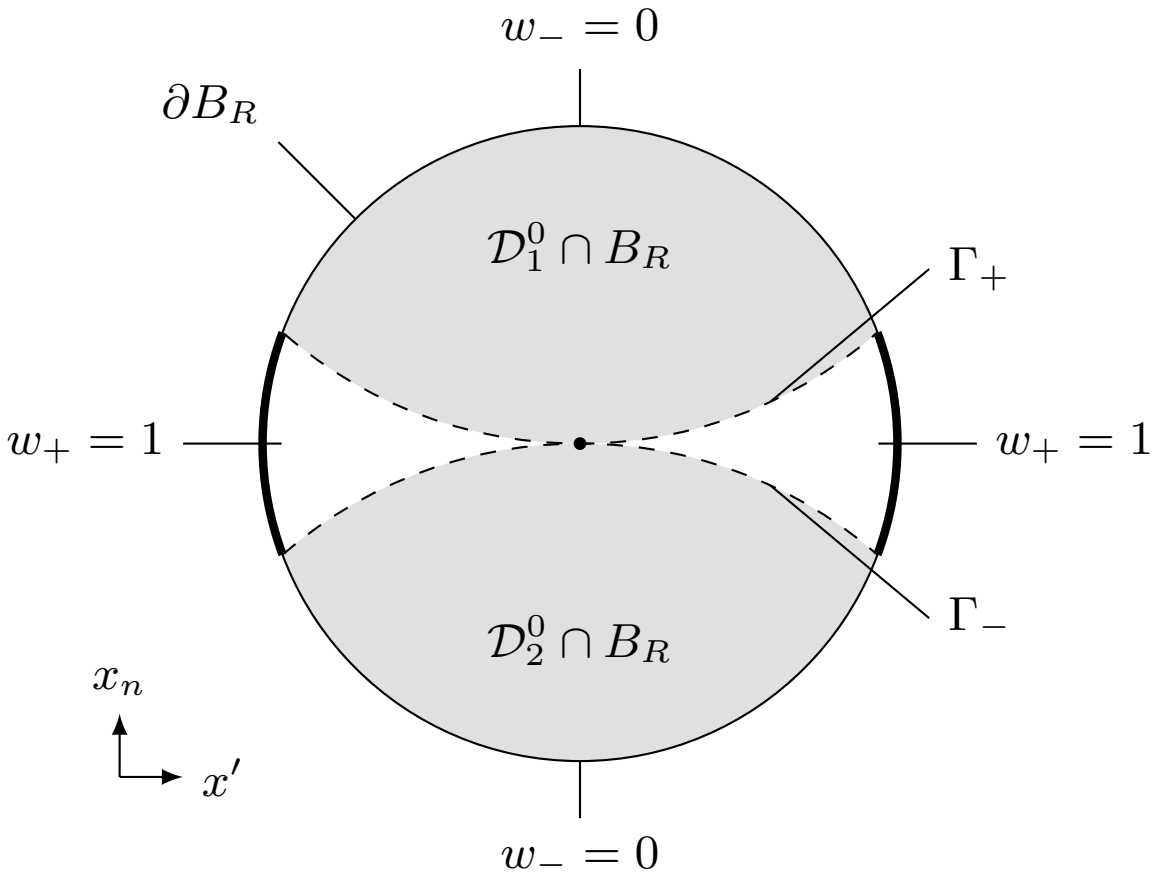

	In this section, we construct a symmetric local solution $w$ in a small ball $B_R$ with $\kappa(w)>0$, by prescribing the value $1$ on $\partial B_R\cap\widetilde\Omega^0$ and the value $0$ on $\partial B_R\cap\cD^0$. See Figure~\ref{fig_local}. Then the interior potential $w_-$ is of order $R$, so that $g(0')$ is small, and a barrier gives a positive lower bound for the vertical average of $w_+$ at $r=R/8$.

	Let $\varepsilon=0$ and $R\in(0,1/2]$, and let $\zeta$ be the function equal to $1$ in $\widetilde\Omega^0\cap B_R$ and to $0$ in $\cD^0\cap B_R$. Then $\zeta\in\mathcal V(B_R)$ is bounded and symmetric, and by Lemma~\ref{lemma_touching}~(c), there exists a unique symmetric local solution $w$ in $B_R$ with $w-\zeta\in\mathcal V_0(B_R)$. By the maximum principle in Lemma~\ref{lemma_touching}~(c), $0\le w\le1$.

	\begin{lemma}\label{lemma_barriers}
		Let $R\in(0,1/2]$, and let $g$ be given by \eqref{def_g} for $w$. Then there exists a constant $C$, depending only on $n$ and $\gamma$, such that
		\begin{enumerate}
			\item $0\le w_-\le 2R/(k\gamma)$ in $\cD^0\cap B_R$;
			\item $[g]_{C^\beta(B'_{3R/4})}\le CR^{1-\beta}/(k\gamma)$;
			\item $w_+(x)\ge(|x'|/R)^{1/\tilde\gamma}$ in $\widetilde\Omega^0\cap B_R$, where $\tilde\gamma:=\min\{\gamma,1\}$.
		\end{enumerate}
	\end{lemma}

	\begin{proof}
		By symmetry, it suffices to consider $\cD^0_1\cap B_R$ in (a) and (b). Let $n_1(x):=x-e_n$ be the outward unit normal vector of $\cD^0_1$. By \eqref{weak_local}, $w_-$ is a weak solution of
		$$
		\Delta w_-=0\quad\mbox{in}~\cD^0_1\cap B_R,\qquad k\partial_{n_1}w_-+\gamma^{-1}w_-=\gamma^{-1}w_+\le\gamma^{-1}\quad\mbox{on}~\partial\cD^0_1\cap B_R,
		$$
		with $w_-=0$ on $\partial B_R\cap\cD^0_1$. Let $\ell$ be the linear function $\ell(x):=2(R-x_n)/(k\gamma)$, which is nonnegative in $\cD^0_1\cap B_R$. Since $x_n\le R\le1/2$ there, a direct computation gives
		$$
		k\partial_{n_1}\ell+\gamma^{-1}\ell\ge\frac{2(1-x_n)}{\gamma}\ge\frac1\gamma\quad\mbox{on}~\partial\cD^0_1\cap B_R.
		$$
		By the comparison principle, $w_-\le\ell\le2R/(k\gamma)$, which proves (a).

		Now we prove (b). Since $0\le w\le1$, the boundary condition gives
		$$
		|\partial_{n_1}w_-|=(k\gamma)^{-1}|w_+-w_-|\le(k\gamma)^{-1}\quad\mbox{on}~\partial\cD^0_1\cap B_R.
		$$
		Let
		$$
		\tilde w(y):=\frac{k\gamma}{R}\,w_-(Ry),\quad y\in R^{-1}(\cD^0_1\cap B_R).
		$$
		Then $|\tilde w|\le2$ in $R^{-1}(\cD^0_1\cap B_R)$ by (a), and $|\partial_{n_1}\tilde w|\le1$ on $R^{-1}(\partial\cD^0_1\cap B_R)$ by the bound above. Note that $R^{-1}(\partial\cD^0_1\cap B_R)$ is a part of a sphere of radius $1/R\ge2$. By the local $W^{1,p}$ estimates for the Neumann problem (see \cite{DongLi21}) and Morrey's inequality on the convex set $R^{-1}\cD^0_1\cap B_{5/6}$, we have
		$$
		[\tilde w]_{C^\beta(R^{-1}\cD^0_1\cap B_{5/6})}\le C,\quad\mbox{that is,}\quad[w_-]_{C^\beta(\cD^0_1\cap B_{5R/6})}\le\frac{CR^{1-\beta}}{k\gamma}.
		$$
		This yields (b).
		
		Finally, we show (c). Recall that $\tilde\gamma=\min\{\gamma,1\}$. In particular, $\tilde\gamma=1$ when $n=2$, since $\gamma>2/n$. Let $\Phi(x):=(|x'|/R)^{1/\tilde\gamma}$. Since $1/\tilde\gamma\ge1$, $n\ge2$, and $x'\neq0'$ in $\widetilde\Omega^0\cap B_R$, by a direct computation,
		$$
		\Delta\Phi=\tilde\gamma^{-1}(\tilde\gamma^{-1}+n-3)R^{-1/\tilde\gamma}|x'|^{1/\tilde\gamma-2}\ge0\quad\mbox{in}~\widetilde\Omega^0\cap B_R.
		$$
		On $\Gamma_\pm$, the tangential part of $\nu$ is $-\nabla h_1/J=-x'$, so that $\partial_\nu\Phi=-\tilde\gamma^{-1}\Phi$. Since $\tilde\gamma\le\gamma$, it follows that
		$$
		\Phi+\gamma\partial_\nu\Phi=(1-\gamma/\tilde\gamma)\Phi\le0\le g\quad\mbox{on}~\Gamma_\pm\cap B_R.
		$$
		Moreover, $\Phi\le1=w_+$ on $\partial B_R\cap\widetilde\Omega^0$. By the comparison principle as in the proof of \cite{DongYangZhu-finite}*{Lemma 2.1}, we have $\Phi\le w_+$, where the integration by parts for $\Phi$ is done in $\widetilde\Omega^0\cap B_R\cap\{|x'|>\rho\}$ with $\rho\to0$, and the boundary term on $\{|x'|=\rho\}$ is nonpositive because $\Phi$ is increasing in $|x'|$.
	\end{proof}

	Now we choose $R$ so that the positive vertical average of $w_+$ dominates the remaining terms in the expansion of $\bar w-g(0')$.

	\begin{proposition}\label{prop_positive_local}
		There exists $R\in(0,1/2]$, depending only on $n$, $k$, and $\gamma$, such that $\kappa(w)>0$.
	\end{proposition}

	\begin{proof}
		Let $R\le8r_0$, where $r_0$ is the constant in Theorem~\ref{thm_local_gradient}, and let $r_1:=3R/4$. By \eqref{weak_local} with $\eta_-=0$, $w_+$ is a weak solution of \eqref{problem_narrow} in $\Omega^0_{r_1}$ with $g$ given by \eqref{def_g}. Since $0\le w_+\le1$, by Lemma~\ref{lemma_barriers}~(a) and (b), there is a constant $C_0$, depending only on $n$, $k$, and $\gamma$, such that $w/C_0$ satisfies the assumptions of Lemma~\ref{lemma_averaged} in $\Omega^0_{r_1}$. Therefore, Lemmas~\ref{lemma_averaged} and \ref{lemma_decomposition} and the definition \eqref{def_kappa} give
		$$
		\bar w(r)-g(0')=\kappa(w)r^{\alpha_0}+p(r),\quad|p(r)|\le C(r+r^\beta)\quad\mbox{for}~r\in(0,3R/16),
		$$
		where $C$ depends only on $n$, $k$, and $\gamma$. By Lemma~\ref{lemma_barriers}~(c), $\bar w(R/8)\ge8^{-1/\tilde\gamma}$, and by Lemma~\ref{lemma_barriers}~(a), $g(0')\le2R/(k\gamma)$. Taking $r=R/8$, we obtain
		$$
		\kappa(w)(R/8)^{\alpha_0}\ge8^{ -1/\tilde\gamma}-\frac{2R}{k\gamma}-|p(R/8)|\ge8^{ -1/\tilde\gamma}-\frac{2R}{k\gamma}-C(R+R^\beta).
		$$
		The right-hand side is positive when $R$ is sufficiently small, depending only on $n$, $k$, and $\gamma$.
	\end{proof}

	From now on, we fix $R$ as in Proposition~\ref{prop_positive_local}, and $w$ denotes the corresponding local solution.

		\section{Choice of the boundary data}\label{sec_datum}

	In this section, we choose symmetric boundary data for which the global solution has a positive leading coefficient. By Lemma \ref{lemma_kappa}, it suffices to approximate the local solution $w$ of Section \ref{sec_local} on an annulus around the origin by global solutions with smooth symmetric boundary data. We obtain the approximation by a duality argument. On the annulus, let $f$ be the difference between $w$ and its projection onto the closure of the restrictions of global solutions. We solve a dual problem with source $f$ in the energy space $\mathcal V_0$.  The unique continuation principle, applied away from the point of contact, shows that the dual solution vanishes outside the outer sphere of the annulus, so it is a test function for the equation of $w$. This gives $f=0$.

	Throughout this section, $\varepsilon=0$. We set
	$$
	\rho_1:=R/4,\quad\rho_2:=R/2,\quad\mbox{and}\quad\cA:=B_{\rho_2}\setminus\overline{B_{\rho_1}}.
	$$
	For $\varphi\in C^\infty(\partial\Omega)$, let $u_\varphi\in\mathcal V$ be the global solution with boundary data $\varphi$. Its restriction to $B_R$ is a local solution in $B_R$, which is symmetric if $\varphi$ is, and in that case $\kappa(u_\varphi)$ is defined by Lemma~\ref{lemma_kappa}. We denote by $\cM$ the closure in $L^2(\cA)$ of the set of restrictions $u_\varphi|_\cA$ with symmetric $\varphi\in C^\infty(\partial\Omega)$. Since $\varphi\mapsto u_\varphi$ is linear, $\cM$ is a closed subspace of $L^2(\cA)$, and its elements are symmetric.

	\begin{lemma}\label{lemma_approximation}
		The restriction of $w$ to $\cA$ belongs to $\cM$.
	\end{lemma}

	\begin{proof}
		Let $\Pi$ be the orthogonal projection of $L^2(\cA)$ onto $\cM$, and let
		$$
		f:=w|_\cA-\Pi(w|_\cA).
		$$
		We need to show that $f=0$. Since $w$ and the elements of $\cM$ are symmetric, so is $f$, and since $f$ is orthogonal to $\cM$,
		\begin{equation}\label{annihilator}
			\int_\cA fu_\varphi=0\quad\mbox{for any symmetric}~\varphi\in C^\infty(\partial\Omega).
		\end{equation}
		We extend $f$ by zero to $\Omega$. By \eqref{coercive}, $\eta\mapsto\int_\cA f\eta$ is a bounded linear functional on $\mathcal V_0$ with respect to the norm  $(I[\eta])^{1/2}$. Hence, by the Lax--Milgram theorem, there exists a unique $z\in\mathcal V_0$ such that
		\begin{equation}\label{auxiliary}
			\mathcal E(z,\eta)=\int_\cA f\eta\quad\mbox{for any}~\eta\in\mathcal V_0.
		\end{equation}
		Since $f$ is symmetric, so is $z$ by the uniqueness. We first show that $z$ vanishes outside $\overline{B_{\rho_2}}$, and then test the equation of $w$ with $z$ to obtain $\int_\cA fw=0$.

		\textbf{Step 1:} The data of $z_+$ on $\partial\Omega$. Since $\cD^0\subset B_2$ and $f=0$ outside $\cA$, $z_+$ is harmonic in $\Omega\setminus\overline{B_2}$, and $z_+=0$ on $\partial\Omega$. By the boundary regularity for the Laplace equation, $z_+$ is smooth up to $\partial\Omega$. Let $\varphi\in C^\infty(\partial\Omega)$ be symmetric. As in the proof of Lemma~\ref{lemma_convergence}, we take $\tilde\varphi\in C^\infty(\overline\Omega)$ such that $\tilde\varphi=\varphi$ on $\partial\Omega$ and $\tilde\varphi=0$ in $B_4$. Then $u_\varphi-\tilde\varphi\in\mathcal V_0$, and $\tilde\varphi$ vanishes in $B_4\supset\cA\cup\cD^0$. By \eqref{annihilator}, \eqref{auxiliary}, the symmetry of $\mathcal E$, and \eqref{weak_touching} with $\eta=z$, we have
		$$
		0=\int_\cA f(u_\varphi-\tilde\varphi)=\mathcal E(z,u_\varphi-\tilde\varphi)=-\mathcal E(z,\tilde\varphi)=-\int_{\Omega\setminus B_4}\nabla z_+\cdot\nabla\tilde\varphi.
		$$
		Integrating by parts, and using $\Delta z_+=0$ in $\Omega\setminus\overline{B_4}$ and $\tilde\varphi=0$ on $\partial B_4$, we obtain
		$$
		\int_{\partial\Omega}\varphi\,\partial_rz_+=0,
		$$
		where $\partial_r$ denotes the radial derivative. Since $z$ is symmetric and $\partial_r$ commutes with the orthogonal maps $(x',x_n)\mapsto(Ox',\pm x_n)$, the restriction $\partial_rz_+|_{\partial\Omega}$ is a smooth symmetric function. Since $\varphi$ is an arbitrary smooth symmetric function, we have $\partial_rz_+=0$ on $\partial\Omega$.

		\textbf{Step 2:} $z=0$ outside $\overline{B_{\rho_2}}$. Since $f=0$ outside $\cA$, $z_+$ is harmonic in $\widetilde\Omega^0\setminus\overline{B_{\rho_2}}$, which is connected. Since $z_+=\partial_rz_+=0$ on $\partial\Omega$, the unique continuation for the Cauchy problem gives $z_+=0$ in $\widetilde\Omega^0\setminus\overline{B_{\rho_2}}$.

		 Since $f=0$ outside $\cA$, $z$ is a weak solution of the transmission problem in \eqref{robin} in $\Omega\setminus\overline{B_{\rho_2}}$, where the interfaces $\partial\cD^0_1$ and $\partial\cD^0_2$ are smooth and disjoint. By the local regularity of solutions as in \cite{DongYangZhu-finite}*{Lemma 2.3}, $z_\pm$ are $C^1$ up to $\partial\cD^0\setminus\overline{B_{\rho_2}}$, so that
		$$
		\partial_\nu z_+=k\partial_\nu z_-=-\gamma^{-1}(z_+-z_-)\quad\mbox{on}~\partial\cD^0\setminus\overline{B_{\rho_2}}
		$$
		in the classical sense. Since $z_+=0$ in $\widetilde\Omega^0\setminus\overline{B_{\rho_2}}$, it follows that $z_-=\partial_\nu z_-=0$ on $\partial\cD^0\setminus\overline{B_{\rho_2}}$. Since $z_-$ is harmonic in the connected open set $\cD^0_i\setminus\overline{B_{\rho_2}}$, the unique continuation for the Cauchy problem gives $z_-=0$ there, $i=1,2$.

		\textbf{Step 3:} Conclusion. Recall that $w$ is a local solution in $B_R$, that is, $w$ satisfies \eqref{weak_local} for any $\eta\in\mathcal V_0(B_R)$. By Step 2, the restriction of $z$ to $B_R$ belongs to $\mathcal V_0(B_R)$, so that $z$ is a test function in \eqref{weak_local} for $w$. Let $\chi\in C^\infty_c(B_R)$ satisfy $\chi=1$ in $B_{3R/4}$. Then $\chi w$, extended by zero to $\Omega$, belongs to $\mathcal V_0$. Since $z$ vanishes outside $\overline{B_{\rho_2}}\subset B_{3R/4}$ and $\chi=1$ in $\cA$, it follows from \eqref{auxiliary}, the symmetry of $\mathcal E_R$, and \eqref{weak_local} with $\eta=z$ that
		$$
		\int_\cA fw=\int_\cA f\chi w=\mathcal E(z,\chi w)=\mathcal E_R(z,w)=0.
		$$
		Since $f$ is orthogonal to $\Pi(w|_\cA)\in\cM$, it follows that
		$$
		\|f\|_{L^2(\cA)}^2=\int_\cA fw-\int_\cA f\,\Pi(w|_\cA)=0.
		$$
		Therefore, $w|_\cA=\Pi(w|_\cA)\in\cM$. The lemma is proved.
	\end{proof}
	
	Combining Lemma~\ref{lemma_approximation} with Lemma~\ref{lemma_kappa}, we also control the leading coefficient.

	\begin{proposition}\label{prop_datum}
		For any $\tau>0$, there exists a symmetric function $\varphi\in C^\infty(\partial\Omega)$ such that the global solution $u_\varphi$ is close to the local solution $w$ in the following sense:
		\begin{equation}\label{close}
			\|u_\varphi-w\|_{L^2(\cA)}<\tau\quad\mbox{and}\quad|\kappa(u_\varphi)-\kappa(w)|<C\tau,
		\end{equation}
		where $C$ depends only on $n$, $k$, and $\gamma$. In particular, there exists such $\varphi$, depending only on $n$, $k$, and $\gamma$, with $\kappa(u_\varphi)>\kappa(w)/2>0$.
	\end{proposition}

	\begin{proof}
		By Lemma~\ref{lemma_approximation}, there exists a symmetric $\varphi\in C^\infty(\partial\Omega)$ with $\|u_\varphi-w\|_{L^2(\cA)}<\tau$. Since $u_\varphi-w$ is a symmetric local solution in $B_R$ and $\kappa$ is linear, Lemma~\ref{lemma_kappa} gives
		$$
		|\kappa(u_\varphi)-\kappa(w)|=|\kappa(u_\varphi-w)|\le C\|u_\varphi-w\|_{L^2(\cA)}<C\tau,
		$$
		where $C$ depends only on $n$, $k$, and $\gamma$. This proves \eqref{close}. Taking $\tau=\kappa(w)/(2C)$, where $\kappa(w)>0$ by Proposition~\ref{prop_positive_local}, we obtain $\kappa(u_\varphi)>\kappa(w)/2>0$.
	\end{proof}

	From now on, we fix a symmetric $\varphi\in C^\infty(\partial\Omega)$ as in Proposition~\ref{prop_datum} with $\kappa(u_\varphi)>0$. Since it is chosen for touching inclusions, $\varphi$ is independent of $\varepsilon$.

	\section{Proof of Theorem~\ref{thm_main}}\label{sec_proof}

	In this section, we prove Theorem~\ref{thm_main} for the boundary data $\varphi$ fixed in Section~\ref{sec_datum}. Recall that $\mu=1$ and $\gamma>2/n$. For $\varepsilon\in(0,1/4)$, let $u^\varepsilon$ be the solution of \eqref{robin}, and let $u^0:=u_\varphi$ be the solution for touching inclusions. We first show that the coefficient $\kappa_\varepsilon$ of the homogeneous solution $\psi_\varepsilon$ in the expansion of the vertical average of $u^\varepsilon_+$ stays away from zero as $\varepsilon\to0$, by comparing $u^\varepsilon$ with $u^0$ at a fixed small radius. By \eqref{psi_bounds}, $\psi_\varepsilon(\sqrt\varepsilon)-\psi_\varepsilon(0)\ge(2^{\alpha_0/2}-1)\varepsilon^{\alpha_0/2}$, and then the mean value theorem gives the lower bound for the gradient.

	Throughout this section, $C$ denotes a positive constant depending only on $n$, $k$, and $\gamma$. Recall that $\varphi$ depends only on these parameters.

	\begin{proof}[Proof of Theorem~\ref{thm_main}]
	\textbf{Step 1:} Uniform estimates. Recall that $\beta=(1+\alpha_0)/2$. Let $r_0$ be the constant in Theorem~\ref{thm_local_gradient}, let $r_1:=8r_0$, and let $\varepsilon\in[0,r_0^2)$. By \eqref{max_principle} for $\varepsilon>0$ and Lemma~\ref{lemma_touching}~(b) for $\varepsilon=0$, we have $|u^\varepsilon|\le\|\varphi\|_{L^\infty(\partial\Omega)}\le C$. Let $g^\varepsilon$ be given by \eqref{def_g} for $u^\varepsilon$. By \eqref{h_bounds}, the map $x'\mapsto(x',\varepsilon/2+h_1(x'))$ is Lipschitz on $B'_{1/2}$, and hence \eqref{uniform_holder_inside} gives
	$$
	|g^\varepsilon(0')|+[g^\varepsilon]_{C^\beta(B'_{1/2})}\le C.
	$$
 As in the proof of Lemma~\ref{lemma_averaged}, the estimate \eqref{local_gradient} and the bounds above give
	\begin{equation}\label{uniform_gradient}
		|\nabla u^\varepsilon_+(x)|\le\frac{C}{(\varepsilon+|x'|^2)^{1/2}}\quad\mbox{in}~\Omega^\varepsilon_{r_1/4}.
	\end{equation}
	Let $\bar u^\varepsilon$ be the vertical average of $u^\varepsilon_+$ as in Section~\ref{sec_zero_mode}. By Lemmas~\ref{lemma_averaged} and \ref{lemma_decomposition}, there is a constant $\kappa_\varepsilon$ such that
	\begin{equation}\label{expansion_eps}
		W_\varepsilon(r):=\bar u^\varepsilon(r)-g^\varepsilon(0')=\kappa_\varepsilon\psi_\varepsilon(r)+p_\varepsilon(r)\quad\mbox{for}~r\in(0,r_1/4),
	\end{equation}
	where $|p_\varepsilon(r)|\le C(r+r^\beta)$. When $\varepsilon=0$, we have $\kappa_0=\kappa(u^0)$ by \eqref{def_kappa}, and $\kappa_0>0$ by the choice of $\varphi$.

	\textbf{Step 2:} The coefficient $\kappa_\varepsilon$ stays positive. We fix $s\in(0,r_1/4)$, depending only on $n$, $k$, and $\gamma$, such that the constant $C$ in the estimate of $p_\varepsilon$ right below \eqref{expansion_eps} satisfies
	$$
	C(s+s^\beta)\le\frac{\kappa_0s^{\alpha_0}}{8},
	$$
	which is possible since $\alpha_0<\beta<1$. By Lemma~\ref{lemma_convergence}, $u^\varepsilon_+\to u^0_+$ pointwise on the vertical segment $\{(se_1',x_n):~|x_n|<h_1(s)\}$, where $e_1'=(1,0,\ldots,0)\in\bR^{n-1}$. The vertical segment of $\Omega^\varepsilon_{r_1}$ above $se_1'$ consists of this segment and two segments of length $\varepsilon/2$. Since $|u^\varepsilon|\le C$, the dominated convergence theorem gives $\bar u^\varepsilon(s)\to\bar u^0(s)$. Moreover, $g^\varepsilon(0')\to g^0(0')$ by Lemma~\ref{lemma_convergence} (cf. Remark \ref{rem2.3}). Hence, there exists $\varepsilon_1\in(0,\min\{s^2,r_0^2\}]$, depending only on $n$, $k$, and $\gamma$, such that
	$$
	|W_\varepsilon(s)-W_0(s)|\le\frac{\kappa_0s^{\alpha_0}}{4}\quad\mbox{for}~\varepsilon\in(0,\varepsilon_1).
	$$
	For such $\varepsilon$, by \eqref{expansion_eps} with $\varepsilon$ and with $0$, and by the choice of $s$,
	$$
	\kappa_\varepsilon\psi_\varepsilon(s)=W_\varepsilon(s)-p_\varepsilon(s)\ge W_0(s)-\frac{\kappa_0s^{\alpha_0}}{4}-\frac{\kappa_0s^{\alpha_0}}{8}\ge\kappa_0s^{\alpha_0}-\frac{\kappa_0s^{\alpha_0}}{2}=\frac{\kappa_0s^{\alpha_0}}{2}.
	$$
	Since $\varepsilon<s^2$, \eqref{psi_bounds} gives $\psi_\varepsilon(s)\le (2es^2)^{\alpha_0/2}\le3s^{\alpha_0}$, and therefore
	\begin{equation}\label{kappa_eps_lower}
		\kappa_\varepsilon\ge  \frac{\kappa_0}{6}\quad\mbox{for}~\varepsilon\in(0,\varepsilon_1).
	\end{equation}

	\textbf{Step 3:} Conclusion. Let $\varepsilon\in(0,\varepsilon_1)$. Since $u^\varepsilon_+$ is continuous up to $\{x'=0\}$, $\psi_\varepsilon(0)=\varepsilon^{\alpha_0/2}$, and $p_\varepsilon(r)\to0$ as $r\to0$, \eqref{expansion_eps} gives $W_\varepsilon(0)=\kappa_\varepsilon\varepsilon^{\alpha_0/2}$. By \eqref{expansion_eps}, \eqref{psi_bounds}, and \eqref{kappa_eps_lower},
	\begin{align*}
		\bar u^\varepsilon(\sqrt\varepsilon)-\bar u^\varepsilon(0)&=\kappa_\varepsilon\big(\psi_\varepsilon(\sqrt\varepsilon)-\varepsilon^{\alpha_0/2}\big)+p_\varepsilon(\sqrt\varepsilon)\\
		&\ge \frac{\kappa_0}{6}\big(2^{\alpha_0/2}-1\big)\varepsilon^{\alpha_0/2}-C\big(\varepsilon^{1/2}+\varepsilon^{\beta/2}\big).
	\end{align*}
	Next, we compare the vertical averages with the values of $u^\varepsilon_+$ on the plane $\{x_n=0\}$. Let $x_\varepsilon:=(\sqrt\varepsilon e_1',0)$. For $|x'|\le\sqrt\varepsilon$, the vertical segment of $\Omega^\varepsilon_{r_1}$ through $x'$ has length of order $\varepsilon$, and $|\partial_nu^\varepsilon_+|\le C\varepsilon^{-1/2}$ on it by \eqref{uniform_gradient}. Hence,
	$$
	|\bar u^\varepsilon(0)-u^\varepsilon_+(0)|+|\bar u^\varepsilon(\sqrt\varepsilon)-u^\varepsilon_+(x_\varepsilon)|\le C\varepsilon^{1/2},
	$$
	and therefore
	\begin{align*}
		u^\varepsilon_+(x_\varepsilon)-u^\varepsilon_+(0)&\ge \frac{\kappa_0}{6}\big(2^{\alpha_0/2}-1\big)\varepsilon^{\alpha_0/2}-C\big(\varepsilon^{1/2}+\varepsilon^{\beta/2}\big)\\
		&\ge \frac{\kappa_0}{12}\big(2^{\alpha_0/2}-1\big)\varepsilon^{\alpha_0/2},
	\end{align*}
	where the last inequality holds for $\varepsilon\in(0,\varepsilon_0)$, with some $\varepsilon_0\in(0,\varepsilon_1]$ depending only on $n$, $k$, and $\gamma$, since $\alpha_0<\beta<1$. By the mean value theorem, there is a point $y\in \{(y_1 e_1', 0): 0 < y_1< \sqrt{\varepsilon}\}$ such that
	$$
	|\nabla u^\varepsilon_+(y)|\ge\frac{u^\varepsilon_+(x_\varepsilon)-u^\varepsilon_+(0)}{\sqrt\varepsilon}\ge \frac{\kappa_0}{12}\big(2^{\alpha_0/2}-1\big)\varepsilon^{\frac{\alpha_0-1}{2}}.
	$$
	This proves \eqref{main_lower} with $c=1$ when $\mu=1$. For general $\mu$, the change of variables in Section~\ref{sec_prelim} gives \eqref{main_lower} with $c=\mu^{-1/2}$. The theorem is proved.
	\end{proof}

	\begin{remark}\label{rem_k_infty}
		The proof of Theorem~\ref{thm_main} applies to the problem in Remark~\ref{rem_k_infty_intro}. Since $u_-$, $w_-$, and $z_-$ are constant in each inclusion, the arguments for them and for $g$ hold trivially, and only the following changes are needed.
		\begin{enumerate}
			\item In the definitions of $\mathcal V$ and $\mathcal V(B_R)$, $v_-$ is required to be constant in each inclusion, and the term with $k$ is removed from $\mathcal E$ and $\mathcal E_R$. The zero-flux conditions are then contained in the weak formulation. For $\varepsilon>0$, the maximum principle and the variational characterization of the solution are proved in \cite{DongYangZhu26}*{Lemmas 2.1 and 2.2}, and the $C^{1,\beta}$ estimate away from the narrow region in \cite{DongYangZhu-finite}*{Lemma 2.3} holds with the same proof.
			\item In the proof of Lemma~\ref{lemma_convergence}, the test functions $\xi$ vanishing in $B_{2\delta}$ satisfy $\xi_-=0$, so we also need to test with the function equal to $1$ in $\cD_i$ and to $0$ elsewhere, $i=1,2$. This gives $\int_{\partial\cD^\varepsilon_i}(u^\varepsilon_+-U^\varepsilon_i)=0$, which passes to the limit, since $u^\varepsilon$ is bounded and, after the translations, converges uniformly near $\partial\cD^0_i\setminus B_\delta$ for every $\delta$. Since every function in $\mathcal V_0$ is a combination of these two functions and a function with $\eta_-=0$, \eqref{weak_touching} follows as before.
			\item In Step 1 of the proof of Lemma~\ref{lemma_kappa}, the Moser iteration is applied to $u_+$ alone, with the constant Robin data, which is bounded by $C\|u\|_{L^2(\cA)}$.
		\end{enumerate}
		With these changes, the proof gives \eqref{main_lower} for perfectly conducting inclusions, where $\varphi$, $c$, $C$, and $\varepsilon_0$ depend only on $n$, $\gamma$, and $\mu$.
	\end{remark}

	 \begin{remark}
     \label{rem6.2}
		Theorem~\ref{thm_main} also holds when $\cD_1$ and $\cD_2$ are balls of different radii $R_1$ and $R_2$ with different conductivities $k_1,k_2\in(0,\infty)$, centered at $(0',R_1+\varepsilon/2)$ and $(0',-R_2-\varepsilon/2)$, and $\Omega$ is a bounded smooth domain which is axially symmetric with respect to the $x_n$-axis and contains $\overline{\cD_1\cup\cD_2}$. In this case,
		$$
		\mu=\frac12\Big(\frac{1}{R_1}+\frac{1}{R_2}\Big),
		$$
		and the function $\varphi$ is radially symmetric in $x'$, but not necessarily even in $x_n$. The proof is the same with the following modifications. The solutions are only radially symmetric in $x'$, so that the interior traces $g_1$ and $g_2$ on $\Gamma_+$ and $\Gamma_-$ are different, and $g(0')$ is replaced with $(g_1(0')+g_2(0'))/2$ in the definition of $W$ and of the leading coefficient $\kappa$. The corresponding local gradient estimate is \cite{DongYangZhu-finite}*{Theorem 3.1}. In Lemma~\ref{lemma_averaged}, the boundary values of $v$ on $\{y_n=1\}$ and $\{y_n=-1\}$ are different, and the two vertical variations satisfy the same bound as $q$. In Lemma~\ref{lemma_barriers}~(c), after the normalization $\mu=1$, the exponent $1/\tilde\gamma$ is replaced by $\max\{1,R_1/\gamma,R_2/\gamma\}$. In the proof of Lemma~\ref{lemma_approximation}, the radial derivative $\partial_rz_+$ on $\partial\Omega$ is replaced by the normal derivative.
	\end{remark}
	\bibliographystyle{amsplain}

\end{document}